\documentclass[onefignum,onetabnum,nohypdvips]{siamart251216}
\usepackage{tikz}
\usepackage{subcaption}
\usepackage{siunitx}
\usetikzlibrary{arrows.meta,decorations.pathmorphing}

\usepackage{mathrsfs,amsmath,amssymb,bm}
\usepackage{amsfonts}
\usepackage{graphicx}
\usepackage{subcaption}
\usepackage{epstopdf}
\usepackage{makecell, rotating}
\usepackage{multirow}
\usepackage{algorithmic, algorithm}
\usepackage{enumerate}
\usepackage{booktabs}
\usepackage{mathtools}
\usepackage{amsmath}

\newtheorem{thm}{Theorem}[section]

\newtheorem{remark}[thm]{Remark}

\makeatletter
\AtBeginDocument{%
  \ifdefined\firstaid@cref@updatelabeldata
    \def\refstepcounter@optarg[#1]#2{%
      \cref@old@refstepcounter{#2}%
      \@ifundefined{cref@#1@alias}%
        {\def\@tempa{#1}}%
        {\def\@tempa{\csname cref@#1@alias\endcsname}}%
      \cref@constructprefix{#2}{\cref@result}%
      \protected@xdef\cref@currentlabel{%
        [\@tempa][\arabic{#2}][\cref@result]%
        \csname p@#2\expandafter\endcsname\csname the#2\endcsname}%
    }%
  \fi
}
\makeatother

\newsiamremark{hypothesis}{Hypothesis}
\crefname{hypothesis}{Hypothesis}{Hypotheses}
\newsiamthm{claim}{Claim}

\usepackage{amsopn}

\makeatletter
\newcommand*{\addFileDependency}[1]{
  \typeout{(#1)}
  \@addtofilelist{#1}
  \IfFileExists{#1}{}{\typeout{No file #1.}}
}
\makeatother

\makeatletter
\renewcommand{\tableofcontents}{%
  \noindent\bfseries\large Contents\par 
  \vspace{0.5em} 
  \@starttoc{toc}%
  \vspace{1em}%
}

\newcommand*\l@section[2]{%
    \normalsize
  \@dottedtocline{1}{0em}{1em}{\bfseries #1}{\bfseries #2}%
}
\newcommand*\l@subsection[2]{%
    \normalsize
  \@dottedtocline{2}{2em}{1.5em}{#1}{#2}%
}
\newcommand*\l@subsubsection[2]{%
    \normalsize
  \@dottedtocline{3}{4em}{2.5em}{#1}{#2}%
}

\renewcommand{\@dotsep}{4.5} 
\makeatother

\usepackage{tikz}
\usepackage{graphicx}

\DeclareGraphicsExtensions{.pdf,.png,.jpg,}

\headers{Accurate Computation of Almost Mathieu Operator}{}

\title{Accurate Computation of Almost Mathieu Operator via Modeling Quasiperiodic Boundary Conditions}

\author{
Kai Jiang\thanks{
    Wuhan Insitute for Math \& AI,
    Wuhan University, Wuhan, Hubei, 430072 China
    (\email{kaijiang@whu.edu.cn},
     \email{qizhou@whu.edu.cn}).
}
\and Tiantian Sun\thanks{
    Hunan Key Laboratory for Computation and Simulation in Science and Engineering,
    Key Laboratory of Intelligent Computing and Information Processing of Ministry of Education,
    School of Mathematics and Computational Science,
    Xiangtan University, Xiangtan, Hunan, 411105 China
    (\email{tiantiansun@smail.xtu.edu.cn},
     \email{zhangjuan@xtu.edu.cn}).
}
\and Juan Zhang\footnotemark[3]
\and Qi Zhou\footnotemark[2]
}

\begin{document}

\maketitle

\begin{abstract}
Quasiperiodic quantum systems exhibit rich phenomena, including Anderson localization, multifractality, and anomalous diffusion, with the almost Mathieu operator (AMO) as a paradigmatic model. Numerical investigation is particularly challenging for Liouville frequencies, where rapidly growing continued-fraction denominators make conventional periodic approximations prohibitively expensive. We develop quasiperiodic boundary conditions (QBC) for finite-domain computations at arbitrary irrational frequencies. By viewing the computational domain as a finite segment of an irrational orbit on the torus and reconstructing exterior boundary values through interpolation from nearby interior points, QBC retain the original irrational frequency and eliminate rational-approximation error. Their accuracy is instead governed by the phase-space coverage of the finite orbit, allowing the system size to be chosen independently of continued-fraction denominators. Using QBC, we reproduce the arithmetic-dependent hierarchical structure of the critical spectrum and obtain finite-size estimates of its box-counting dimension that stabilize as the domain grows, whereas periodic and open boundary conditions oscillate. We further resolve extended, critical, and localized eigenstates, recover the denominator-controlled hierarchy of localized eigenfunctions, and quantify the multifractal scaling of critical states through the inverse participation ratio and fractal dimension $D_2$, with stable eigenspace convergence that rational approximations fail to provide. For dynamics, we establish a finite-size stability estimate on nested domains and develop an adaptive domain-enlargement strategy that controls boundary effects, enabling efficient long-time simulations of distinct transport regimes, including ballistic spreading and anomalous critical dynamics.
\end{abstract}



\section{Introduction}
\label{sec:introduction}

\begin{figure}
    \centering
    \includegraphics[width=0.7\linewidth]{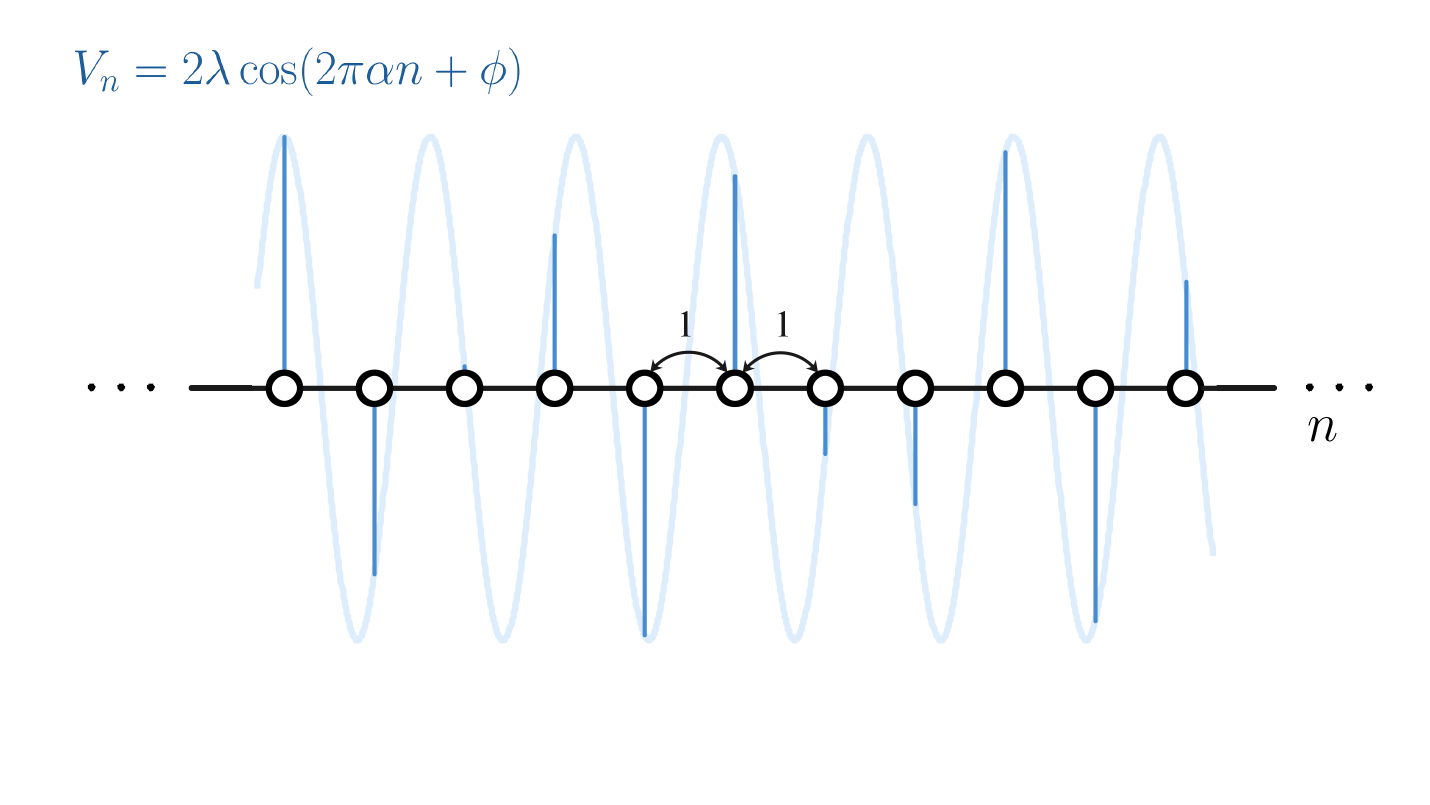}
    \caption{Schematic representation of the AMO.}
    \label{fig:Model}
\end{figure}

Quasiperiodic Schr\"odinger operators describe electronic, wave, and transport phenomena in incommensurate systems, exhibiting Anderson localization, multifractal scaling, and anomalous diffusion \cite{S-1985}.
The almost Mathieu operator (AMO) is one of the most representative models of this class of operators; it originated from the tight-binding description of electrons on a two-dimensional lattice subject to a perpendicular magnetic field \cite{H-1976,A-A-1980}. Its one-dimensional form, acting on \(\ell^2(\mathbb Z)\), is given by
\begin{equation}
    \label{eq:amo-def}
(H_{\alpha,\lambda,\theta}\psi)_n = (\psi_{n+1}+\psi_{n-1}) +2\lambda\cos(2\pi\alpha n+\theta)\psi_n, \qquad n\in\mathbb Z,
\end{equation}
where $\lambda$ is the coupling strength, $\theta$ is the phase, and $\alpha \in \mathbb{R} \setminus \mathbb{Q}$ is an irrational frequency. For convenience, we consider $\theta = 0$. The potential exhibits a quasi-periodic structure, and a schematic diagram of the model is shown in Fig. \ref{fig:Model}. 

Despite its simple form, the AMO shows rich spectral, eigenstate, and dynamical behavior. It has attracted sustained interest in both physics and mathematics.
In physics, the AMO is a classic model for studying electronic states, localization-delocalization transitions, and quantum transport in quasiperiodic systems~\cite{L-C-C-2012, L-C-Z-2026}. 
It undergoes a sharp spectral transition: for \(|\lambda|<1\) the spectrum is purely absolutely continuous, while at the critical coupling \(|\lambda|=1\) it becomes purely singular continuous for Diophantine frequencies; localization occurs only for \(|\lambda|>e^{\beta(\alpha)}\). At this critical point, the eigenstates are neither Bloch-like extended states nor exponentially localized states, but instead display multifractal scaling and anomalous dynamical behavior. The AMO has also been realized in experiments with ultracold atoms in quasiperiodic optical lattices~\cite{G-C-M-C-M-G-M-2008}. In mathematics, the AMO is the central model in the spectral theory of quasiperiodic Schr\"odinger operators. Its spectrum is a Cantor set for all nonzero couplings and all irrational frequencies, which solves the Ten Martini problem \cite{A-J-2009}. Moreover, its spectral properties are not governed by the coupling alone, as the arithmetic of the irrational frequency plays an equally essential role. Let \(p_n/q_n\) be the continued fraction approximants of \(\alpha\), and let
\begin{equation}
\beta(\alpha)=\limsup_{n\to\infty}\frac{\ln q_{n+1}}{q_n}
\label{eq:beta}
\end{equation}
be the exponential rate at which \(\alpha\) is approximated by rationals.  Here \(\beta(\alpha)=0\) for Diophantine frequencies, while \(\beta(\alpha)>0\) for frequencies that are exponentially well approximated by rationals. Sharp phase transition results show that, for almost every phase \(\theta\), the spectrum is purely absolutely continuous for \(|\lambda|<1\), purely singular continuous for \(1\le|\lambda|<e^{\beta(\alpha)}\), and pure point with exponentially decaying eigenfunctions for \(|\lambda|>e^{\beta(\alpha)}\) \cite{A-Y-Z-2017,A-J-Z-2018}. These distinct spectral types also lead to distinct quantum dynamics: ballistic transport in the absolutely continuous regime \cite{Z-Z-2017}, anomalous transport in the singular continuous regime \cite{D-T-2007}, and dynamical localization in the localization regime. Diophantine and Liouville frequencies thus give rise to different phenomena in the spectrum, the eigenfunctions, and the dynamical evolution.

Although the mathematical theory of the AMO is by now highly developed, the reliable numerical realization of this infinite-lattice operator on finite computational domains remains a nontrivial problem. However, numerical computation can only be performed on finite-size systems, whereas the AMO is defined on the infinite lattice \(\ell^2(\mathbb Z)\). This mismatch raises the finite-size computation problem, that is, how to accurately approximate the infinite-lattice operator within a finite computational domain.

Calculating the AMO at a finite size to get accurate results in both physics and theory requires an appropriate choice of boundary conditions. Traditional boundary conditions include periodic boundary conditions (PBC) and open boundary conditions (OBC), for which the irrational frequency $\alpha$ is approximated by continued-fraction approximants $\{p_n/q_n\}$, introducing a Diophantine error~\cite{J-L-Z-2025} and makes the potential periodic with period \(q_k\). The computational size N is therefore tied to the denominator sequence \(\{q_k\}\). For Diophantine frequencies such as the golden mean, the denominators grow moderately, and PBC or OBC work well. For Liouville frequencies, however, the denominators can grow extremely rapidly, and PBC or OBC computations become prohibitively expensive. Moreover, in long-time dynamical simulations, a fixed computational domain must be large enough to keep the wave packet away from the boundary. Otherwise, boundary effects contaminate the dynamics. On the other hand, an unnecessarily large domain wastes computation.

PBC and OBC both approximate the irrational frequency \(\alpha\) by a rational number, so the underlying quasiperiodic orbit of the potential is replaced by a rational closed orbit. We therefore employ the quasiperiodic boundary condition (QBC) proposed in \cite{H-J-L-2026}, which keeps \(\alpha\) unchanged and treats the finite computational domain as a segment of the original irrational orbit. The accuracy of QBC is controlled by the coverage of the phase space by the finite segment, rather than by the Diophantine error of rational approximation. Consequently, QBC can be applied at arbitrary system sizes, and the computational size is no longer tied to the continued-fraction denominators \(\{q_k\}\). This is especially advantageous for Liouville frequencies, whose denominators grow extremely rapidly.

To address the finite-size approximation problem, we apply the quasiperiodic boundary condition (QBC) to the finite-size computation of the AMO. Our main contributions are as follows.
\begin{itemize}
\item We formulate the QBC discretization of the AMO while keeping the original irrational frequency, and we characterize the resulting finite-size approximation through the coverage of the parent torus by the finite irrational orbit.
\item We compute the spectrum across different arithmetic classes of frequencies. In particular, QBC resolves the arithmetic-dependent hierarchical structure of the critical spectrum and provides finite-size estimates of its box-counting dimension without replacing the prescribed irrational frequency.
\item We study the extended, critical, and localized eigenstates and quantify the multifractal behavior of the critical states through the inverse participation ratio and the fractal dimension \(D_2\).
\item We establish a finite-size stability estimate for wave-packet evolution on nested computational domains. This leads to a successive domain enlargement strategy, in which the computational region grows only when boundary effects become significant. Numerical comparisons show that this strategy substantially reduces the computational cost of long-time evolution while retaining the accuracy of a fixed large-domain calculation.
\end{itemize}

The remainder of this paper is organized as follows. Section~\ref{sec:conventional_bc} discusses the limitations of conventional periodic and open boundary conditions and quantifies the associated Diophantine error. Section~\ref{sec:qbc} formulates the QBC discretization of the AMO and describes the finite-orbit approximation underlying the boundary reconstruction. Section~\ref{sec:spectral} investigates the finite-size spectral computation and the fractal geometry of the critical spectrum. Section~\ref{sec:eigenstates} studies the corresponding eigenstates and their multifractal scaling properties. Section~\ref{sec:dynamical} considers the time-dependent problem, establishes the finite-size stability of the QBC dynamics, and develops a successive domain enlargement strategy for long-time wave-packet evolution. Finally, Section~\ref{sec:conclusion} concludes the paper.

\section{Conventional Boundary Conditions}
\label{sec:conventional_bc}
The AMO is defined on the infinite lattice \(\ell^2(\mathbb Z)\) through Eq.~\eqref{eq:amo-def}, whereas numerical computations must be performed on a finite domain
\begin{equation}
      \Omega_N
    =
    \left\{
    \left\lfloor-N/2\right\rfloor+1,
    \ldots,
    \left\lfloor N/2\right\rfloor
    \right\},
    \label{eq:finite_domain}
\end{equation}
Because the AMO contains the nearest neighbor terms $\psi_{n-1}$ and $\psi_{n+1}$, restricting the lattice index to $n\in\Omega_N$ requires the exterior values $\psi_{\left\lfloor-N/2\right\rfloor}$ and $\psi_{\left\lfloor N/2\right\rfloor+1}$ in the equations at $n=\left\lfloor-N/2\right\rfloor+1$ and $n=\left\lfloor N/2\right\rfloor$, respectively. These values are not determined by the finite domain restriction itself and therefore need to be given appropriate boundary conditions. In this section, we introduce the two conventional choices, open boundary conditions (OBC) and periodic boundary conditions (PBC), and discuss the finite size errors associated with them.

In conventional finite-size calculations, both OBC and PBC are constructed after replacing the irrational frequency $\alpha$ with a rational approximation $p/q$, \begin{equation}
    \alpha\approx\frac{p}{q}.
\end{equation}
Then the resulting onsite potential is periodic with period \(q\).
These two boundary conditions use the same rationalized potential but impose different boundary conditions on the exterior values.

Under OBC, the exterior values are set to zero,
\begin{equation}
    \psi_{\left\lfloor-N/2\right\rfloor}=0,\qquad \psi_{\left\lfloor N/2\right\rfloor+1}=0.
\end{equation}
This cuts the hopping terms across the two ends of the finite chain.
Under PBC, the two ends are connected by imposing
\begin{equation}
    \psi_{\left\lfloor-N/2\right\rfloor}=\psi_{\left\lfloor N/2\right\rfloor},\qquad \psi_{\left\lfloor N/2\right\rfloor+1}=\psi_{\left\lfloor-N/2\right\rfloor+1}.
\end{equation}
The finite chain is therefore treated as a ring.

\begin{figure}[htbp]
    \centering
    \includegraphics[width=0.55\linewidth]{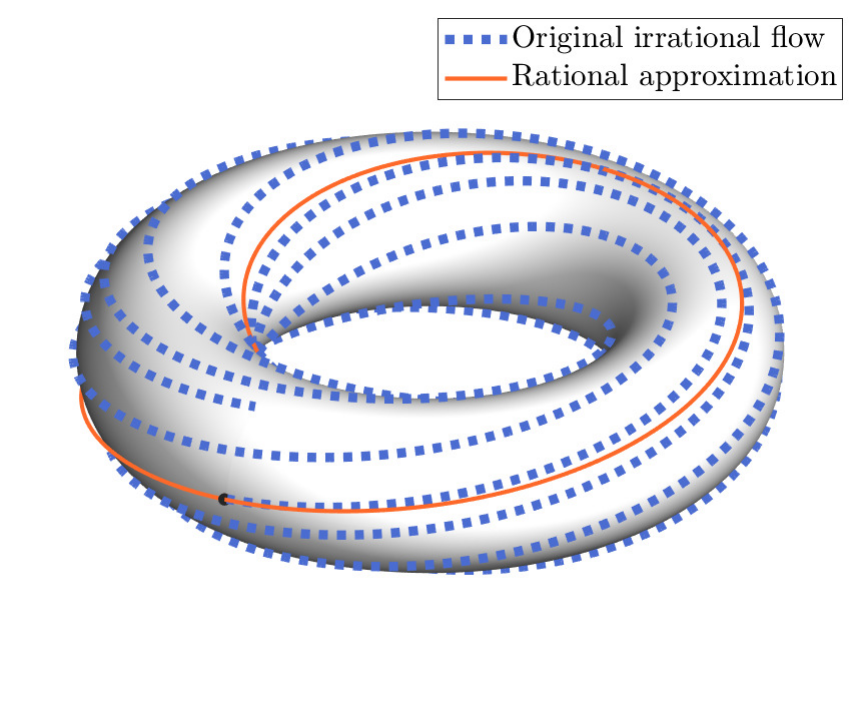}
    \caption{Rational approximation of an irrational quasiperiodic orbit. The
    prescribed irrational frequency $\alpha $ is replaced by a convergent
    $p/q$, producing a closed orbit with period $q_k$.}
    \label{fig:rational_orbit}
\end{figure}

Although OBC and PBC impose different boundary closures, both are based on the same rational replacement of the original irrational frequency.
For an irrational frequency \(\alpha\), the onsite potential \(V_j=2\lambda\cos(2\pi\alpha j+\theta)\) is not periodic, and a finite chain cannot be closed periodically in a way that fits this potential.
PBC and  OBC replace the irrational frequency by a rational approximation 
$\alpha\approx\frac{p}{q}$.
After this replacement, the potential is periodic with period \(q\). The onsite potential is sampled at the phases
$$\vartheta_j=2\pi\alpha j\bmod 2\pi,\qquad j\in\mathbb Z,$$
on the torus \(\mathbb T=\mathbb R/(2\pi\mathbb Z)\).
For irrational \(\alpha\), more phase points are generated as \(N\) increases. In the limit \(N\to\infty\), these points form a dense, non-closed orbit on \(\mathbb T\). However, the rationalized frequency \(p/q\) yields a closed orbit consisting of \(q\) distinct phases, as illustrated in Fig.~\ref{fig:rational_orbit}.

As shown in Fig. \ref{fig:rational_orbit}, rational approximation replaces the originally dense, non-closed orbit with a closed one. The finite system thus corresponds to a nearby rational periodic problem rather than a finite segment of the original irrational problem.

For a given computational size \(N\), define the associated rational frequency as
\begin{equation}
    \alpha_N = \frac{\operatorname{round}(N\alpha)}{N}.
    \label{eq:alpha_N}
\end{equation}
Among rational numbers with denominator \(N\), this choice gives the closest
one to \(\alpha\).

Over a computational domain of size \(N\), this difference gives the normalized phase mismatch, i.e., the Diophantine error,
\begin{equation}
    \varepsilon_D(N)
    =N\left|\alpha-\alpha_N\right|
    =\left|N\alpha-\operatorname{round}(N\alpha)\right|.
    \label{eq:diophantine_error}
\end{equation}

To quantify how this frequency approximation affects the quasiperiodic function itself, we further consider the difference between the cosine modulation associated with the original irrational frequency $\alpha$ and that associated with its rational approximation $\alpha_N$. For a computational domain centered at the origin, the two boundary target points are
\begin{equation}
b_L=\left\lfloor-N/2\right\rfloor,
\qquad
b_R=\left\lfloor N/2 \right\rfloor+1 .
\end{equation}
The corresponding function error is defined as
\begin{equation}
\varepsilon_F(N)
=
\max_{|n|\le \lfloor \frac{N}{2}\rfloor}
\left|
\cos(2\pi\alpha n)
-\cos(2\pi\alpha_N n)
\right|.
\label{eq:rational_function_error}
\end{equation}
Thus, $\varepsilon_D(N)$ measures the phase mismatch introduced by the rational approximation, whereas $\varepsilon_F(N)$ measures its resulting error at the level of the quasiperiodic modulation. Since PBC and OBC employ the same rational approximation $\alpha_N$, they share the same $\varepsilon_D(N)$ and $\varepsilon_F(N)$.

\begin{figure}[htbp]
    \centering
    \begin{subfigure}{0.42\linewidth}
        \centering
        \includegraphics[width=\linewidth]{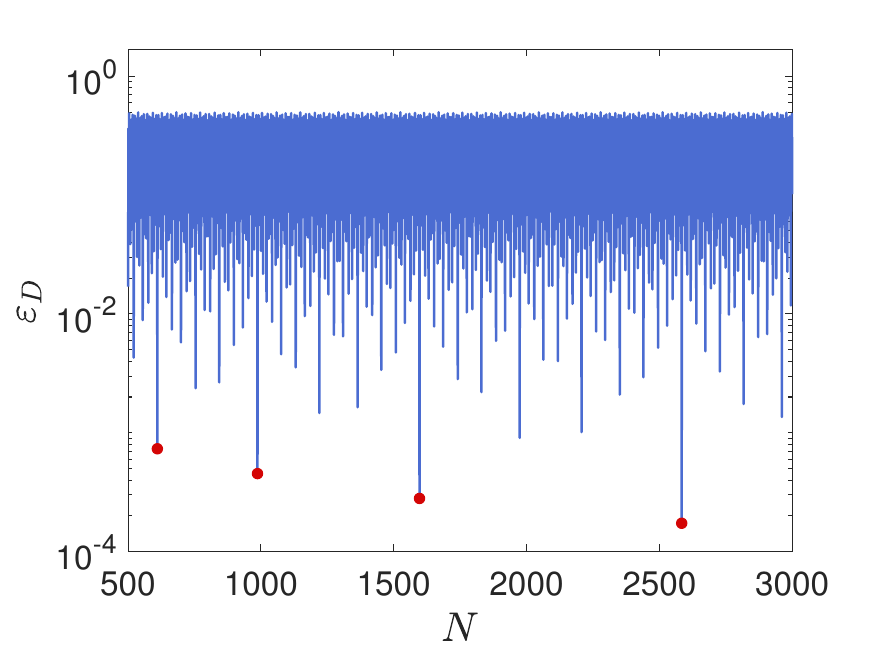}
        \subcaption*{(a)}
    \end{subfigure}
    \begin{subfigure}{0.42\linewidth}
        \centering
        \includegraphics[width=\linewidth]{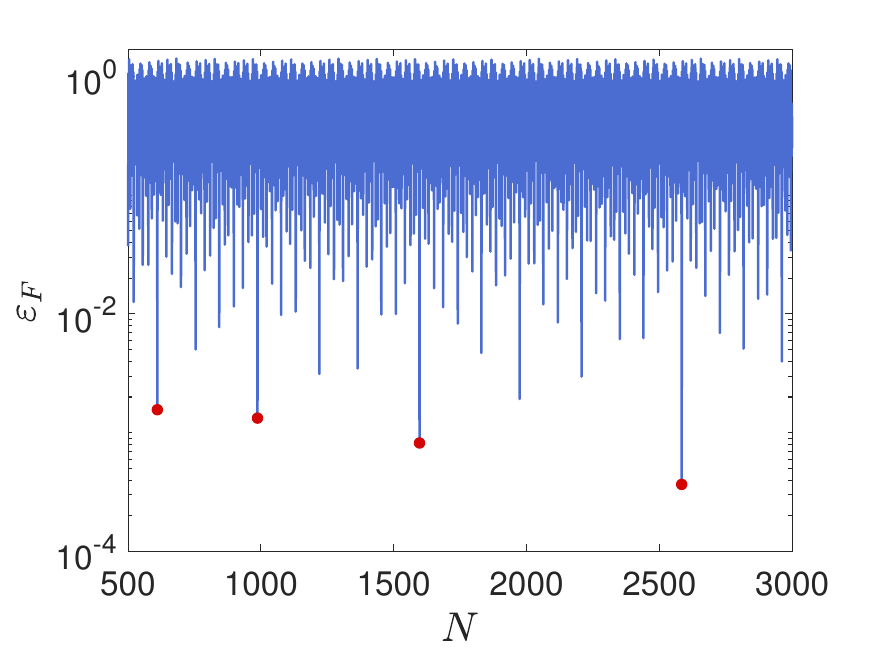}
        \subcaption*{(b)}
    \end{subfigure}
    \caption{Diophantine and function errors for the golden-mean frequency
\(\alpha=(\sqrt{5}-1)/2\). (a) Diophantine error \(\varepsilon_D\) and (b) function error \(\varepsilon_F\). The red points mark the system sizes \(N=q_k\) at which the errors attain their minima.}
    \label{fig:Dio_error}
\end{figure}

Fig.~\ref{fig:Dio_error} shows rational approximation error \(\varepsilon_D\) and \(\varepsilon_F\) for $\alpha = \frac{\sqrt{5}-1}{2}$. The two errors have comparable magnitudes and show the same dependence on the computational size $N$. Neither error decreases steadily as $N$ increases.  Instead, both curves decrease monotonically only at certain special values of $N$, as marked by the red points in Fig.~\ref{fig:Dio_error}, and these special values are precisely the locations of the best rational approximants. They are determined by the continued-fraction expansion of \(\alpha\),
\begin{equation}
    \alpha
    =a_0+\frac{1}{a_1+\frac{1}{a_2+\frac{1}{a_3+\cdots}}}
    =[a_0;a_1,a_2,a_3,\ldots].
\end{equation}
whose truncation after the \(k\)th term gives the rational number $p_k/q_k = [a_0;a_1,\ldots,a_k]$. 
The corresponding denominators $q_k$ are exactly the system sizes at which both errors attain their minima.
Thus, the error in the quasiperiodic function follows the same best approximation structure as the Diophantine error.

At the computational size \(N=q_k\), the Diophantine error becomes
\begin{equation}
    \varepsilon_D(q_k)
    =\left|q_k\alpha-p_k\right|
    <\frac{1}{q_{k+1}}.
    \label{eq:diophantine_error_convergent}
\end{equation}
Thus, the denominator sequence \(\{q_k\}\) gives the system sizes at which
particularly small phase mismatches are obtained.

This behavior directly restricts the computational sizes used by both
conventional OBC and PBC calculations. When \(\alpha\) is replaced by
\(p_k/q_k\), the potential has period \(q_k\). The computational size is
therefore chosen as
\begin{equation}
    N=mq_k,\qquad m\in\mathbb Z^+,
\end{equation}
so that the finite system contains an integer number of periods.
Consequently, the available system sizes are tied to the denominator
sequence \(\{q_k\}\).

For the golden-mean frequency, the denominators \(q_k\) form the Fibonacci
sequence and grow at a moderate rate. For a Liouville frequency, however,
successive denominators can be separated by a very large gap. Reaching the
next significant reduction in the rational approximation error may therefore
require a sharp increase in the computational size. This restriction affects
both OBC and PBC because both are constructed from the same rational approximation \(p_k/q_k\).

\section{Quasiperiodic Boundary Conditions for the Almost Mathieu Operator}
\label{sec:qbc}

To ensure that the error decreases monotonically with increasing system size, and to achieve highly accurate results for both Diophantine and Liouville $\alpha$ at an affordable computational cost, this section introduces quasiperiodic boundary condition (QBC) for the finite-size AMO while retaining the original irrational frequency.

\subsection{Quasiperiodic boundary condition}
The quasiperiodic boundary condition (QBC) \cite{H-J-L-2026}  is based on the higher-dimensional
periodic representation of a quasiperiodic function,
\begin{equation}
f(x)=F\bigl(\Phi_x^{\boldsymbol P}\bigr),\qquad
\Phi_x^{\boldsymbol P}=\boldsymbol P^T x\pmod{\mathbb Z^n},
\label{eq:qbc-embedding}
\end{equation}
where $F$ is a periodic parent function defined on the higher-dimensional
torus $\mathbb T^n$, and the columns of the projection matrix
$\boldsymbol P$ are $\mathbb Q$-linearly independent.  When the components of
$\boldsymbol P$ are rationally independent, the physical coordinate traces a
dense, non-closed irrational orbit on the parent torus.

For a finite computational domain $\Omega$, QBC prescribes the boundary
values of the quasiperiodic function by evaluating the periodic parent
function at the corresponding phases on the torus,
\begin{equation}
f(x)=F\bigl(\Phi_x^{\boldsymbol P}\bigr),\qquad x\in\partial\Omega.
\label{eq:qbc-boundary-value}
\end{equation}
Thus, instead of approximating the prescribed irrational orbit by a nearby
closed rational orbit, QBC retains the original irrational orbit and regards
the finite computational domain as a finite segment of this orbit.  The
boundary information is recovered from the periodic structure of the parent
torus, without rationalizing the frequency.

\begin{figure}[htbp]
    \centering
    \includegraphics[width=0.65\linewidth]{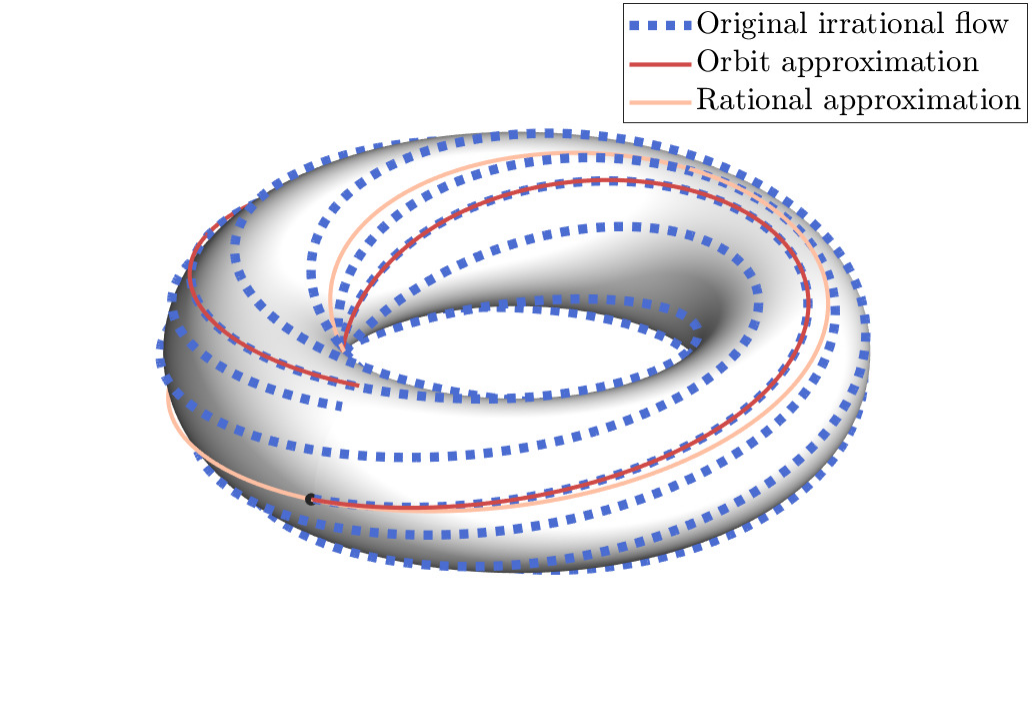}
    \caption{Rational approximation and orbit approximation of an irrational quasiperiodic orbit.}
    \label{fig:orbits_comparison}
\end{figure}

Because the original irrational parameters are retained, the orbit
approximation error in QBC is not caused by rationalizing the frequency.
Instead, it is determined by how well the finite irrational orbit covers the
parent torus as shown in Fig. \ref{fig:orbits_comparison}. Let
$X_N=\{x_j\}_{j=1}^{N}$ be the finite set of sampling points and let
\begin{equation}
Y_N^{\boldsymbol P}
=\bigl\{\Phi_{x_j}^{\boldsymbol P}:1\leq j\leq N\bigr\}\subset\mathbb T^n
\label{eq:qbc-phase-set}
\end{equation}
be the corresponding phases on the torus.  For a target phase
$y^\ast\in\mathbb T^n$, the local phase-space error is
\begin{equation}
\mathrm{dist}_{\mathbb T^n}\bigl(y^\ast,Y_N^{\boldsymbol P}\bigr)
=\min_{1\leq j\leq N}
\mathrm{dist}_{\mathbb T^n}\bigl(y^\ast,\Phi_{x_j}^{\boldsymbol P}\bigr),
\label{eq:qbc-local-error}
\end{equation}
and the global error is measured by the covering radius of the finite orbit,
\begin{equation}
\rho_D(N)
=\sup_{y\in\mathbb T^n}
\min_{1\leq j\leq N}
\mathrm{dist}_{\mathbb T^n}\bigl(y,\Phi_{x_j}^{\boldsymbol P}\bigr).
\label{eq:qbc-covering-radius}
\end{equation}
Since $Y_N^{\boldsymbol P}\subset Y_{N+1}^{\boldsymbol P}$, the covering satisfies $\rho_D(N+1)\leq\rho_D(N)$. As a result, the orbit approximation error keeps decreasing as $N$ grows, without the strong oscillations seen in the Diophantine error. This means $N$ can be increased to improve the accuracy of the QBC approximation and does not have to be chosen from a sequence of best-approximation denominators.

\begin{figure}[htbp]
    \centering
    \begin{subfigure}{0.42\linewidth}
        \centering
        \includegraphics[width=\linewidth]{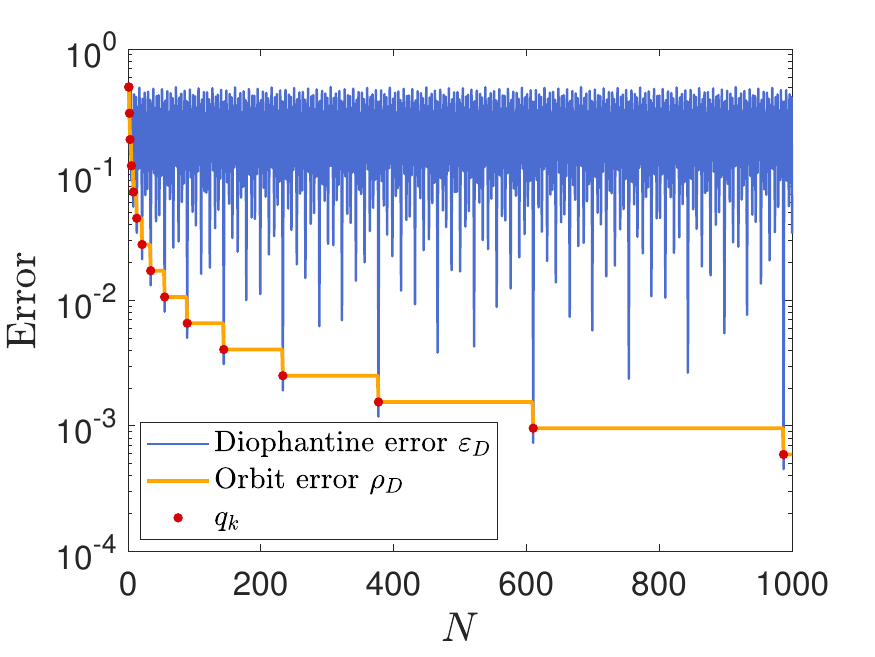}
        \subcaption*{(a)}
    \end{subfigure}
    \begin{subfigure}{0.42\linewidth}
        \centering
        \includegraphics[width=\linewidth]{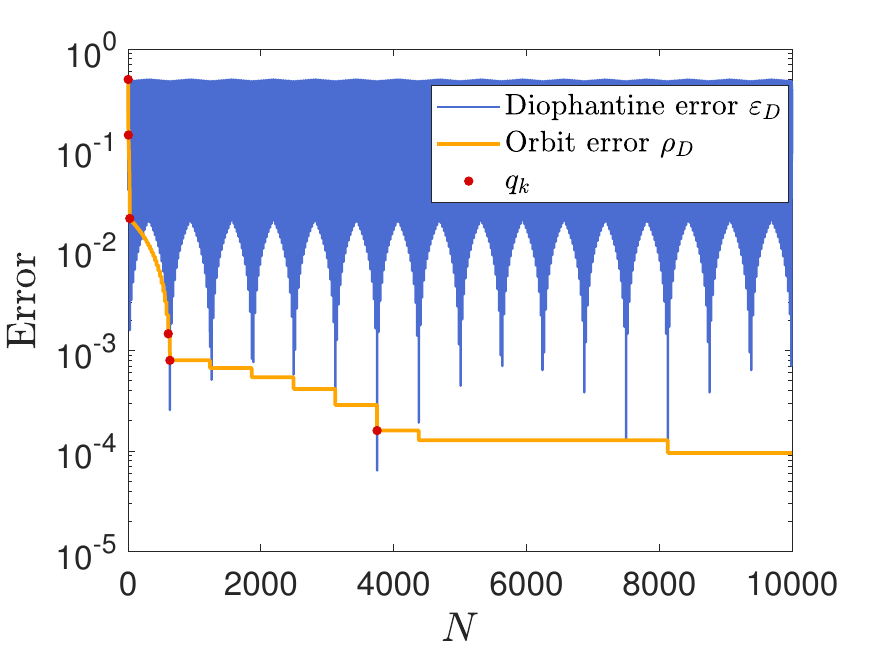}
        \subcaption*{(b)}
    \end{subfigure}
    \caption{Comparison of the QBC orbit covering error \(\rho_D\) and the
Diophantine error \(\varepsilon_D\).
(a) Golden-mean frequency
\(\alpha=(\sqrt{5}-1)/2\).
(b) Liouville frequency
\(\alpha=\sum_{j=1}^{\infty}5^{-j!}\).
}
    \label{fig:qbc_error_comparison_draft}
\end{figure}

Fig.~\ref{fig:qbc_error_comparison_draft} compares the Diophantine error
\(\varepsilon_D(N)\) and the QBC orbit-covering error \(\rho_D(N)\) for two
irrational frequencies,
\(\alpha=(\sqrt{5}-1)/2\) and
\(\alpha=\sum_{j=1}^{\infty}5^{-j!}\).
For both frequencies, clear reductions in \(\rho_D(N)\) occur at system sizes
associated with the continued-fraction denominators \(q_k\). However, the two
errors behave differently between these sizes. The Diophantine error varies
strongly with \(N\) and becomes small only when \(N\) is close to a
best-approximation denominator. In contrast, \(\rho_D(N)\) is monotonically
non-increasing and decreases step by step as the finite orbit grows.
At \(N=q_k\), the Diophantine error can be smaller than the QBC covering
error because \(p_k/q_k\) is specifically chosen as a best rational
approximation to \(\alpha\). The advantage of QBC is therefore not a smaller
error at every \(q_k\), but a stable improvement with increasing \(N\)
without restricting the computational size to the denominator sequence.
It should be emphasized that these numerical errors characterize the approximation of the irrational frequency and its associated orbit, but do not necessarily reflect the approximation error of the entire finite system.

\subsection{QBC modeling and numerical implementation for the AMO}
We now apply the QBC to the AMO. The AMO is a lattice model, and its physical
coordinate only takes integer values. 
For the AMO, which has a quasiperiodic potential $V_j = 2\lambda\cos(2\pi\alpha j)$, we take the projection matrix
\begin{equation}
\boldsymbol P=(1,\alpha).
\end{equation}
Under this projection, each lattice site \(j\) corresponds to a point on the higher-dimensional torus \(\mathbb T^2\) through the mapping
\begin{equation}
\Phi_j^{\boldsymbol P}
=\boldsymbol P^T j \pmod{\mathbb Z^2}
=(j,\alpha j) \pmod{\mathbb Z^2} = (0,\alpha j) \pmod{\mathbb Z^2}
\in\mathbb T^2.
\label{eq:qbc-lattice-phase}
\end{equation}
The first component of \(\Phi_j^{\boldsymbol P}\) is \(j\). Since \(j\) is an integer, this component equals zero on the torus. Let \(\vartheta_j = \alpha j \pmod 1\) be the second component. Then all these points lie on the circle
\begin{equation}
\Gamma_0=\{(0,\vartheta):\vartheta\in\mathbb T\}\subset\mathbb T^2.
\label{eq:qbc-circle}
\end{equation}
By the Kronecker-Weyl theorem, for any irrational number $\alpha$, 
$$
\overline{\vartheta_j = \alpha j/\mathbb{Z}: j\in\mathbb{Z}} = \mathbb{T},
$$

\begin{figure}[htbp]
    \centering
    \includegraphics[width=0.9\linewidth]{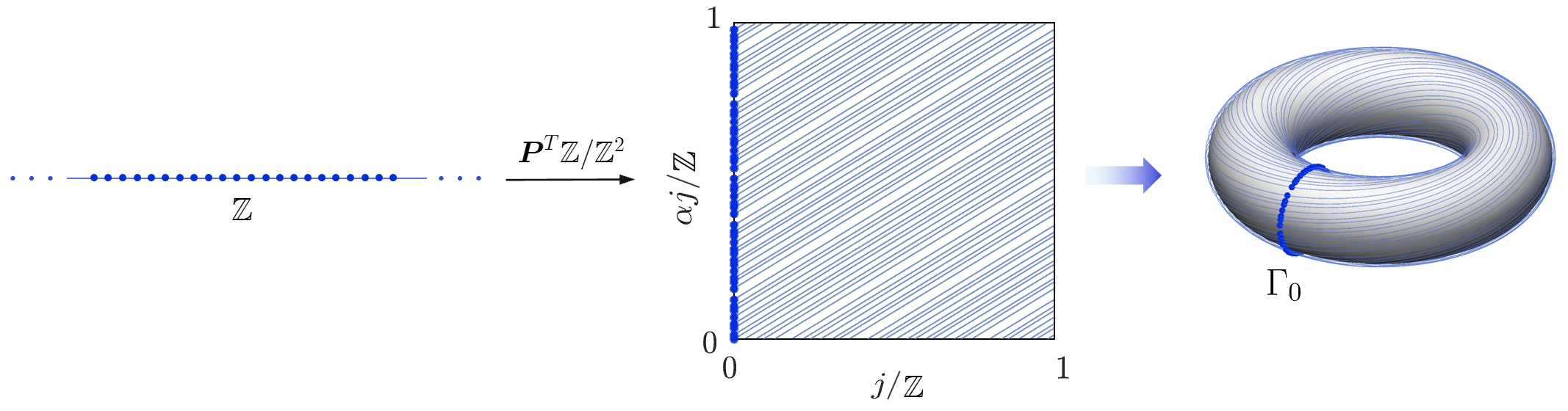}
    \caption{Torus representation of AMO}
    \label{fig:AMO_tour}
\end{figure}

As illustrated in Fig.~\ref{fig:AMO_tour}, the lattice sites of the AMO, i.e., the domain $\mathbb{Z}$, are mapped onto the circle $\Gamma_0$ and become dense on it as the computational domain is enlarged. This gives a two-dimensional torus representation of the AMO.

For numerical computation, we restrict the lattice to a finite domain
\begin{equation}
\Omega_N=\{n_-,\ldots,n_+\},\qquad
n_-:=\lfloor-N/2\rfloor+1,\qquad
n_+:=\lfloor N/2\rfloor.
\end{equation}
Through the position relation \(j\mapsto\vartheta_j\), we identify the wave
function with a function on \(\Gamma_0\), still denoted by \(\psi\), so that
\begin{equation}
\psi_j=\psi(\vartheta_j).
\end{equation}
The two exterior sites are
\(b_L=n_--1=\lfloor-N/2\rfloor\) and
\(b_R=n_++1=\lfloor N/2\rfloor+1\), with positions
\begin{equation}
\vartheta_b=\alpha b\pmod 1,\qquad b\in\{b_L,b_R\}.
\end{equation}
The boundary value is \(\psi_b=\psi(\vartheta_b)\).

\begin{figure}[htbp]
    \centering
    \includegraphics[width=0.9\linewidth]{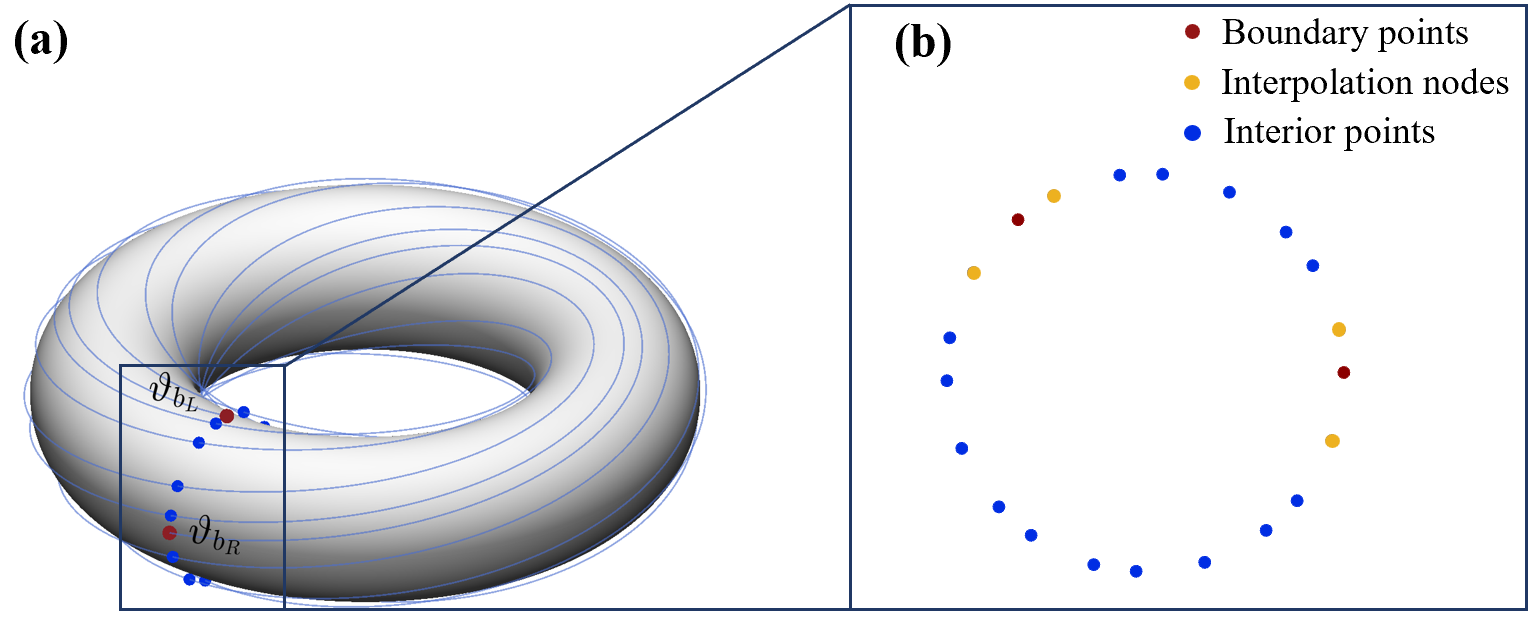}
    \caption{Interpolation of the boundary value from nearby interior points.}
    \label{fig:AMO_tour_interpolation}
\end{figure}

Since \(\vartheta_b\) lies outside \(\Omega_N\), as shown in Fig.~\ref{fig:AMO_tour_interpolation}(a), the value \(\psi_b\) is not
known. 
Assume that \(\psi\) has sufficient regularity on \(\Gamma_0\). The
interior points \(\vartheta_j\) are dense on \(\Gamma_0\), so there are always
interior points close to \(\vartheta_b\). Hence the boundary value can be
recovered from the known values at these nearby points. Specifically, we choose the two interior points on the circle closest to \(\vartheta_b\) and use them to interpolate the boundary value.
This procedure is illustrated in Fig.~\ref{fig:AMO_tour_interpolation}(b).
We therefore use the finite point recovery method~\cite{J-Z-Z-2024} to recover the boundary values.

For each boundary site \(b\), let \(\mathcal I_b\subset\Omega_N\) be the set
of the \(m\) interior sites whose phases are closest to \(\vartheta_b\) under
the circular distance,
\begin{equation}
\mathcal I_b=\{r_1,\ldots,r_m\}.
\end{equation}
In this one-dimensional setting, we fix \(m=2\), so that the two nearest interior phases are used for the reconstruction.
The selected points are all close to \(\vartheta_b\).  Lagrange interpolation then
gives
\begin{equation}
\psi_b^{\mathrm{QBC}}
=\sum_{k\in\mathcal I_b}\omega_b(k)\psi_k,
\label{eq:qbc-reconstruction}
\end{equation}
where
\begin{equation}
\omega_b(k)
=\prod_{r\in\mathcal I_b\setminus\{k\}}
\frac{\vartheta_b-\vartheta_r}{\vartheta_k-\vartheta_r},
\quad k\in\mathcal I_b,
\qquad
\omega_b(k)=0,\quad k\notin\mathcal I_b.
\label{eq:qbc-weight}
\end{equation}

Define the weight vector
\begin{equation}
\boldsymbol{\omega}_b
=\bigl(\omega_b(n_-),\ldots,\omega_b(n_+)\bigr)^T,
\qquad b\in\{b_L,b_R\}.
\end{equation}
Under the ordering
\(\boldsymbol\psi_N=(\psi_{n_-},\ldots,\psi_{n_+})^T\), substituting the
boundary reconstruction into the equations at \(j=n_-\) and \(j=n_+\)
gives the QBC matrix
\begin{equation}
\resizebox{\linewidth}{!}{$\displaystyle
H_{\mathrm{QBC}}=
\begin{pmatrix}
V_{n_-}+\omega_{b_L}(n_-)
&1+\omega_{b_L}(n_-+1)
&\omega_{b_L}(n_-+2)
&\cdots
&\omega_{b_L}(n_+)
\\
1
&V_{n_-+1}
&1
&\ddots
&0
\\
0
&\ddots
&\ddots
&\ddots
&\vdots
\\
\vdots
&\ddots
&1
&V_{n_+-1}
&1
\\
\omega_{b_R}(n_-)
&\cdots
&\omega_{b_R}(n_+-2)
&1+\omega_{b_R}(n_+-1)
&V_{n_+}+\omega_{b_R}(n_+)
\end{pmatrix}
$}
\label{eq:qbc-matrix}
\end{equation}
where \(V_j=V(\vartheta_j)\). The interior rows are the same as those of the
tridiagonal matrix; only the first and last rows are modified by the boundary
reconstruction.

We now measure the error of the QBC reconstruction at the level of the
quasiperiodic function. We use the same modulation \(f(x)=\cos(2\pi\alpha x)\)
and the same boundary sites as in the definition of \(\varepsilon_F\). For a
boundary site \(b\), the interpolated value and the exact value are
\begin{equation}
\widetilde f_b
=\sum_{k\in\mathcal I_b}\omega_b(k)\cos(2\pi\vartheta_k),
\qquad
f_b=\cos(2\pi\vartheta_b).
\end{equation}
Define the QBC function error
\begin{equation}
\rho_F(N)
=\max_{b\in\{b_L,b_R\}}
\left|\cos(2\pi\vartheta_b)
-\sum_{k\in\mathcal I_b}\omega_b(k)\cos(2\pi\vartheta_k)\right|.
\label{eq:qbc-function-error}
\end{equation}
Unlike \(\varepsilon_F\), which measures the function error over the entire computational domain, \(\rho_F\) is defined only at the two boundary sites. The reason is that rational approximation replaces the original irrational orbit by a closed rational orbit, as illustrated in Fig.~\ref{fig:orbits_comparison}, which shifts the phase at every lattice site. QBC, by contrast, retains the exact irrational orbit and truncates it on the finite domain, so the interior points remain exact; the error arises solely from reconstructing the two exterior boundary values via local interpolation.

\begin{figure}[htbp]
    \centering
    \begin{subfigure}{0.43\linewidth}
        \centering
        \includegraphics[width=\linewidth]{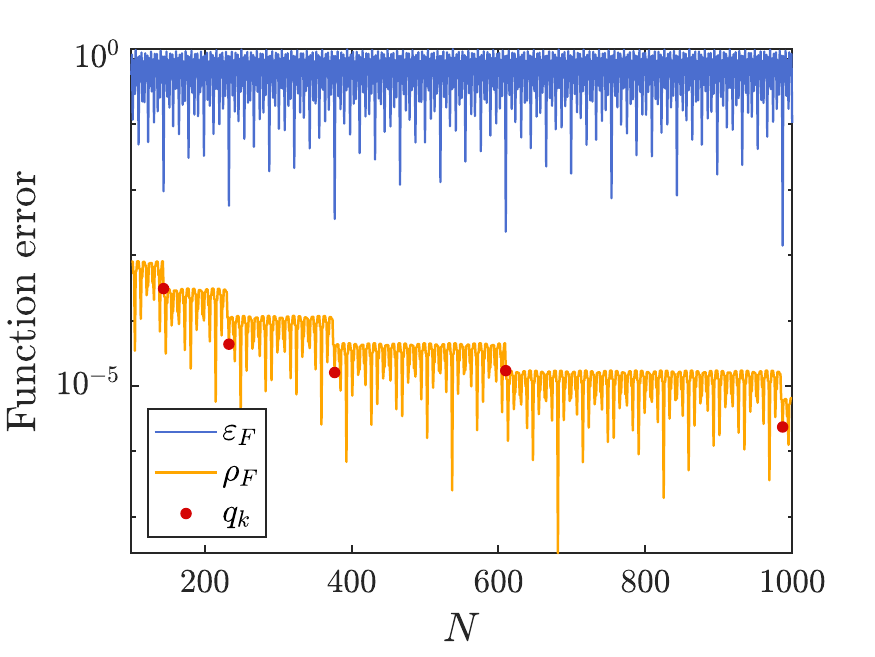}
        \subcaption*{(a)}
    \end{subfigure}
    \begin{subfigure}{0.43\linewidth}
        \centering
        \includegraphics[width=\linewidth]{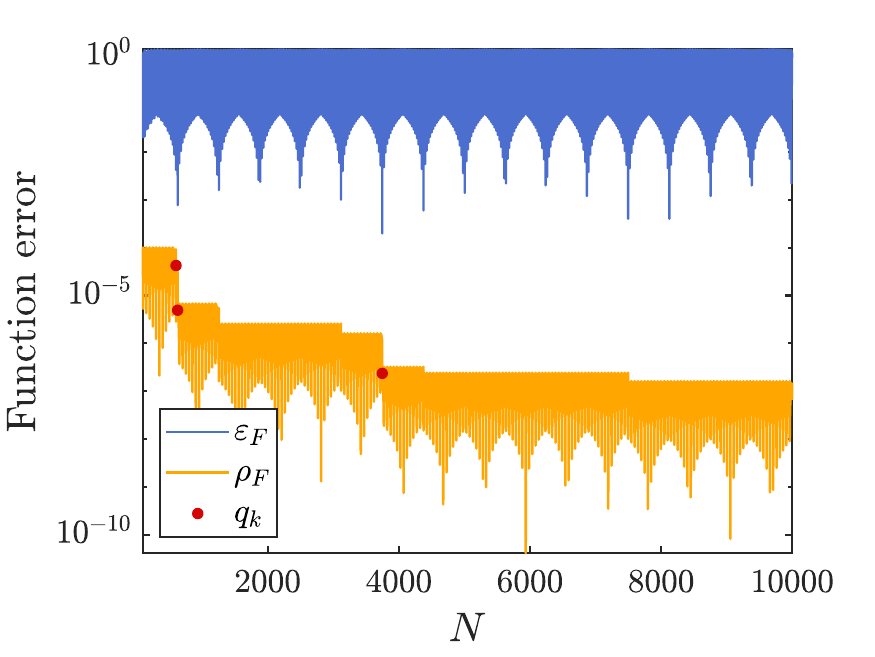}
        \subcaption*{(b)}
    \end{subfigure}
    \caption{Comparison of the QBC interpolation function error \(\rho_F\)
    and the rational-approximation function error \(\varepsilon_F\) for $\alpha = \frac{\sqrt{5}-1}{2}$ and $\alpha = \sum\limits_{j=1}^{\infty} \frac{1}{5^{j!}}$. Red dots mark the best-approximation sizes
    \(q_k\).}
    \label{fig:qbc-function-error}
\end{figure}

Fig.~\ref{fig:qbc-function-error} compares \(\rho_F\) with
\(\varepsilon_F\) for two frequencies. For both the golden-mean and the
Liouville frequency, \(\rho_F\) is much smaller than \(\varepsilon_F\). Both
errors decrease at the best-approximation sizes \(q_k\). Between these sizes,
\(\varepsilon_F\) returns to a value close to one, while \(\rho_F\) stays small and only staircase-like oscillations. The oscillation of \(\rho_F\) occurs because the boundary
sites change with \(N\), and the distances from the boundary phase to its
nearest interior points also change. For the Liouville frequency, the gap
between the two errors is even larger. Its denominators \(q_k\) are far apart,
so \(\varepsilon_F\) remains large over a wide range, whereas \(\rho_F\) keeps
decreasing. Thus, the QBC function error decreases steadily, and the system size is not restricted to the sequence \(\{q_k\}\).

\section{Spectral Computation and Box Dimension}
\label{sec:spectral}
In this section, we use QBC to compute the finite-size spectra of the AMO.
We examine the spectral types across coupling regimes, the convergence of the
spectral distribution, and the  box dimension of the critical spectrum.

\subsection{Spectral classification and finite-size convergence}





The spectral type of the AMO is governed by the coupling strength \(\lambda\) and the arithmetic properties of the irrational frequency \(\alpha\), characterized by the exponent \(\beta(\alpha)\) defined in Eq.~\eqref{eq:beta}. For any irrational \(\alpha\), the spectrum is purely absolutely continuous when \(|\lambda|<1\) for all phases \(\theta\), whereas at the critical point \(|\lambda|=1\), it is purely singular continuous for almost every \(\theta\). Moreover, in the regime \(1\leq|\lambda|<e^{\beta(\alpha)}\), the spectrum is purely singular continuous for all \(\theta\), while for \(|\lambda|>e^{\beta(\alpha)}\), it becomes pure point with exponentially localized eigenfunctions for almost every \(\theta\) \cite{A-J-Z-2018}. We next investigate the finite-size energy spectra of the AMO using QBC.

\begin{figure}
    \centering
    \includegraphics[width=0.9\linewidth]{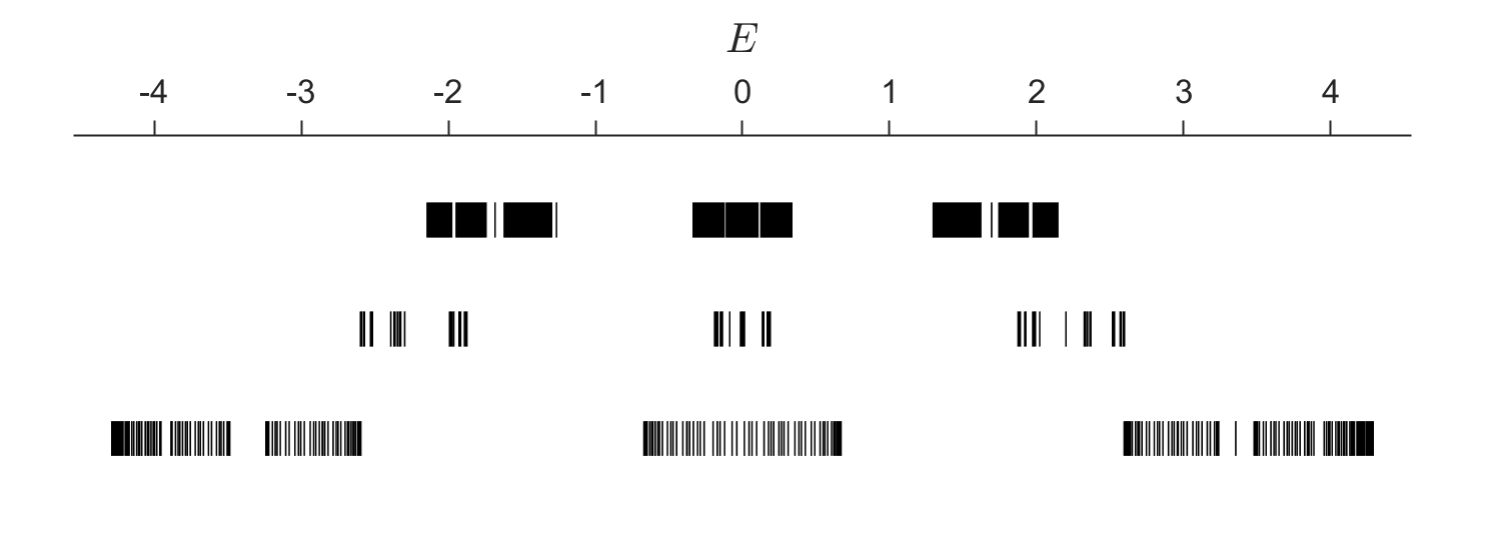}
    \caption{From top to bottom, the spectra of the AMO for \(\lambda=0.5,1,1.5\), corresponding to the absolutely continuous, singular continuous, and pure point spectra, respectively. Vertical lines indicate the eigenvalues from the finite-size QBC discretization.}
    \label{fig:Spectral_ECL}
\end{figure}

In Fig.~\ref{fig:Spectral_ECL}, we take \(\alpha=(\sqrt5-1)/2\), a Diophantine
number with \(\beta(\alpha)=0\). We choose \(\lambda=0.5,1,1.5\), corresponding
to the absolutely continuous, singular continuous, and pure point regimes.
The computed eigenvalues are dense in the first two regimes, with adjacent
eigenvalues very close. They are sparse and clearly separated in the pure
point regime.

The distinction between the spectral types also leads to different strategies for assessing numerical convergence. A pure point spectrum consists of isolated eigenvalues, allowing for a direct comparison of individual eigenvalues across computations performed on different domains. In contrast, for absolutely continuous and singular continuous spectra, the infinite operator is not characterized by a discrete set of isolated eigenvalues. Finite-size discretization replaces the continuous spectral set with a finite collection of eigenvalues. As the computational domain expands, the spacing between these eigenvalues decreases, causing them to become dense.
Therefore, there is no natural point-by-point correspondence between the eigenvalues obtained at different system scales.

To measure the convergence of the finite-size spectra, we define the spectral
coverage ratio
\begin{equation}
R_J(I)
=\frac{1}{N_J}\#\left\{E_k^{(J)}\in I\right\},
\end{equation}
where \(I\) is a fixed energy interval, and \(\{E_k^{(J)}\}_{k=1}^{N_J}\)
are the eigenvalues of the \(N_J\)-dimensional Hamiltonian
\(H_J^{\mathrm{QBC}}\). Thus, \(R_J(I)\) is the fraction of eigenvalues that
lie in \(I\). In the following, we take \(\alpha=(\sqrt5-1)/2\) and
\(I=[-1,1]\), and compute \(R_J\) for increasing \(J\).

\begin{figure*}[!htbp]
    \centering
    \begin{minipage}{0.49\linewidth}
        \centering
        \includegraphics[width=\linewidth]{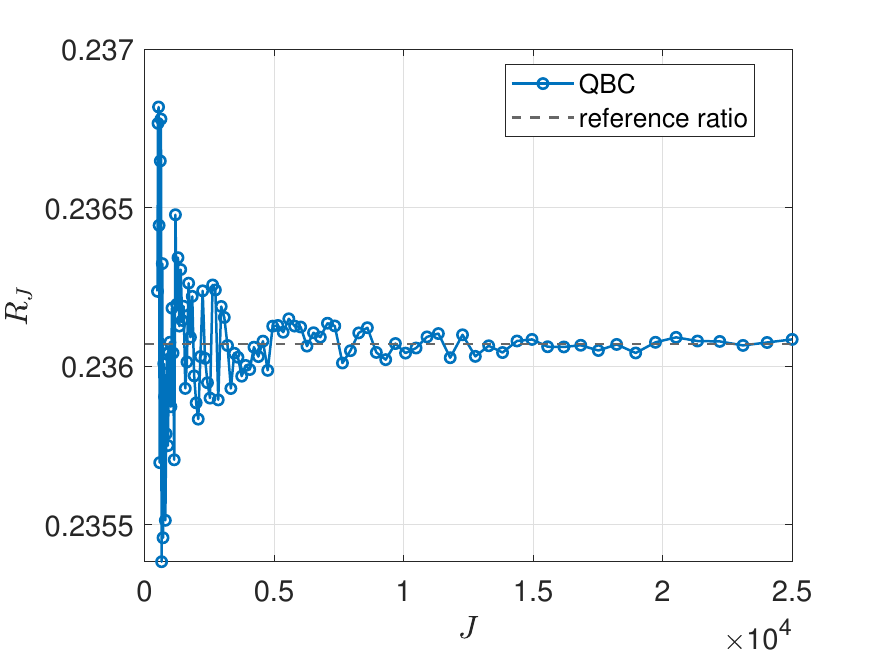}
        \subcaption*{(a) Critical }
    \end{minipage}
    \hfill
    \begin{minipage}{0.49\linewidth}
        \centering
        \includegraphics[width=\linewidth]{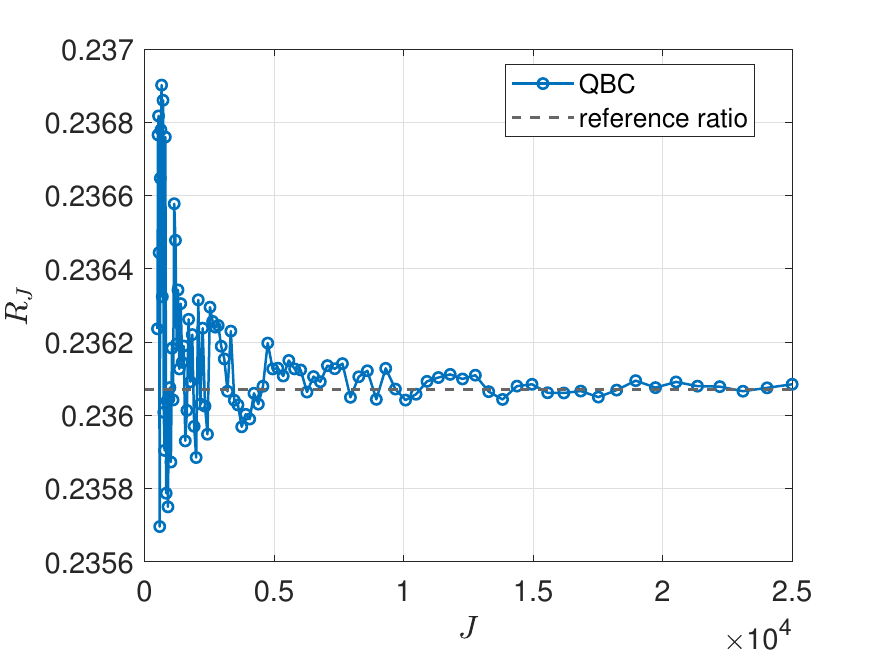}
        \subcaption*{(b) Extended}
    \end{minipage}
    \caption{Convergence of the spectral coverage ratio \(R_J([-1,1])\) at the
    golden-mean frequency. (a) Critical case. (b) Extended case.}
    \label{fig:AMO_full_spectrum_Convergence}
\end{figure*}

Fig.~\ref{fig:AMO_full_spectrum_Convergence} shows the convergence of
\(R_J([-1,1])\) for the critical and extended cases. In both cases, \(R_J\)
stabilizes as the size increases. This shows that the QBC discretization gives
a convergent spectral distribution within the fixed energy interval.

\subsection{Fractal geometry and box-counting dimension}
In addition to the distinction between different spectral types, the
almost Mathieu operator possesses a highly nontrivial spectral geometry.
For irrational frequencies, its spectrum is not a union of finitely many
intervals, but has a Cantor structure.  The famous ``Ten Martini Problem'' \cite{S-1982} asserts that $H_{\lambda,\alpha,\theta}$ has a Cantor spectrum for all irrational $\alpha$ and all non-zero $\lambda$. This conjecture was proved by Avila and Jitomirskaya in \cite{A-J-2009}. The Cantor structure of the spectrum is closely related to the arithmetic properties of the irrational frequency. In particular, the continued-fraction expansion of $\alpha$ determines the hierarchy of rational approximations, which in turn governs the nested structure of spectral clusters and gaps.

\begin{figure*}[!htbp]
    \centering
        \includegraphics[width=1\linewidth]{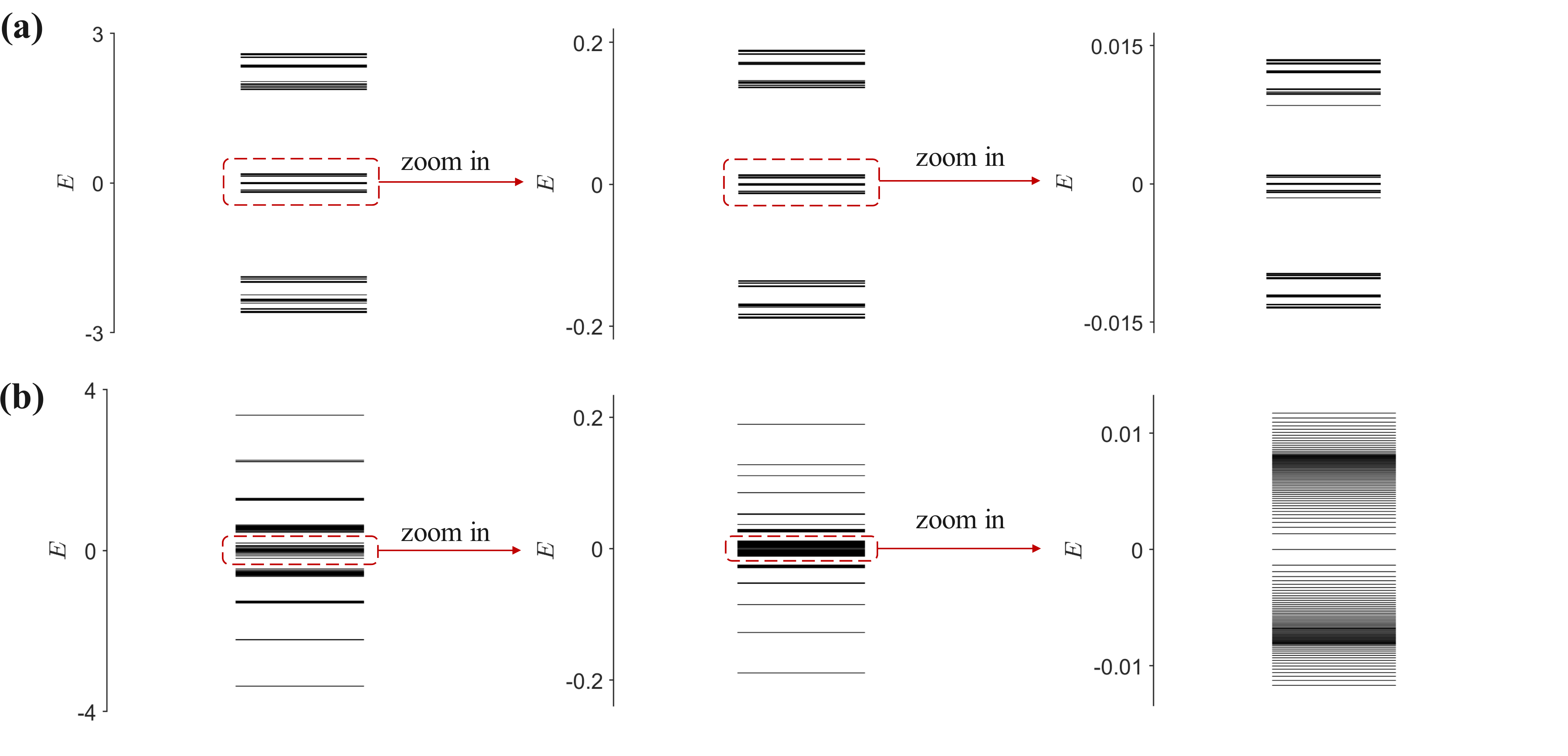}
    \caption{Successive magnifications of the QBC spectra for $N=8000$ at
    (a) the golden-mean frequency
    $\alpha=(\sqrt{5}-1)/2$ and (b) the Liouville frequency
    $\alpha=\sum_{k=1}^{\infty}10^{-k!}$. Both spectra exhibit nested
    clusters and gaps over the resolved energy scales.}
    \label{fig:AMO_spectral_zoom}
\end{figure*}

Fig.~\ref{fig:AMO_spectral_zoom} illustrates the fine-scale spectral structures for two representative irrational frequencies. In both cases, successive magnification reveals additional spectral gaps and increasingly refined clusters, consistent with the Cantor structure predicted by the Ten Martini theorem \cite{A-J-2009}. The golden-mean case exhibits a relatively regular hierarchy of spectral-band splitting, whereas the Liouville case displays a markedly nonuniform multiscale structure.

This difference can be understood through the continued fraction structure of the irrational number. Semiclassical analysis of the critical AMO model reveals that the hierarchical decomposition of the energy spectrum is governed by the partial quotients in the continued fraction expansion $\alpha=[0;a_1,a_2,\ldots]$. At each level of the renormalization process, the number, width, and spacing of the spectral sub-bands are determined by the subsequent partial quotients $a_{m+1}, a_{m+2}, \ldots$ \cite{W-1987,H-S-1989, H-L-Q-Z-2026}. Thus, the continued fraction expansion provides the underlying arithmetic hierarchy for the multiscale fragmentation of the energy spectrum. For $\alpha = \frac{\sqrt5-1}{2} = [0;1,1,1,\ldots]$, the constant partial quotients result in a relatively uniform arithmetic hierarchy, consistent with the regular splitting pattern observed in Fig.~\ref{fig:AMO_spectral_zoom}(a). In contrast, for $\alpha=\sum_{k=1}^{\infty}10^{-k!} = [0;9,11,99,\dots]$, the partial quotients vary across a vast range of scales, leading to extremely high-precision rational approximations at specific levels. Correspondingly, Fig.~\ref{fig:AMO_spectral_zoom}(b) illustrates a more non-uniform hierarchical structure of spectral clusters and gaps.

These arithmetic-controlled spectral structures are resolvable without rational approximation of irrational frequencies, demonstrating that QBC preserves the fine spectral information of the original quasiperiodic frequencies. The results reveal that the AMO spectrum exhibits a Cantor-like hierarchical structure, which motivates a quantitative characterization. In numerical computations, the box-counting dimension $\dim_{\mathrm B}(\Sigma)$ is typically employed for this purpose and is defined as follows
\begin{equation}
\dim_{\mathrm B}(\Sigma)
=\lim_{\varepsilon\to0}
\frac{\log\mathcal N_\varepsilon(\Sigma)}{\log(1/\varepsilon)},
\label{eq:box-dimension}
\end{equation}
where $\mathcal N_\varepsilon(\Sigma)$ is the minimum number of intervals of length $\varepsilon$ required to cover the spectrum $\Sigma$. 
For the $\alpha=\frac{\sqrt{5}-1}{2}$, Wilkinson and Austin \cite{W-A-1994} provided numerical and heuristic evidence that the box-counting dimension is approximately $\dim_{\mathrm B}(\Sigma)\approx 0.498$ with rational approximants.



Previous numerical estimates of the box-counting dimension of the critical AMO spectrum focused mainly on the golden-mean frequency. Here, we use QBC to estimate the dimension at finite sizes. We consider four irrational frequencies: the golden mean, the higher-order algebraic irrational $\sqrt[15]{7}$, and the two Liouville frequencies $\sum_{j=1}^{\infty}6^{-j!}$ and $\sum_{j=1}^{\infty}10^{-j!}$. The results are shown in Table~\ref{tab:AMO_box-dimension}.

\begin{table}[htbp]
    \centering
    \caption{Finite-scale QBC estimates of the box-counting dimension of the critical AMO spectrum at two system sizes.}
    \label{tab:AMO_box-dimension}
    \setlength{\tabcolsep}{7pt}
    \begin{tabular}{ccccc}
        \toprule
        $\alpha$
        & $\dfrac{\sqrt{5}-1}{2}$
        & $\sqrt[15]{7}$
        & $\displaystyle\sum_{j=1}^{\infty}6^{-j!}$
        & $\displaystyle\sum_{j=1}^{\infty}10^{-j!}$ \\
        \midrule
        $N$ & 6000 & 6000 & 6000 & 6000 \\
        $\dim_{\mathrm B}(\Sigma)$ & 0.4959 & 0.4681 & 0.6688 &   0.6550 \\
        \addlinespace[2pt]
        $N$ & 10946 & 12280 & 46656 & 10009 \\
        $\dim_{\mathrm B}(\Sigma)$ & 0.4991 & 0.4790 & 0.7022 & 0.7019 \\
        \bottomrule
    \end{tabular}
\end{table}

For the golden-mean frequency, the QBC estimate increases from $0.4959$ at $N=6000$ to $0.4991$ at $N=10946$. This is close to the earlier value of about $0.498$~\cite{W-A-1994}. The agreement gives an independent check of the finite-size QBC calculation. For the higher-order algebraic frequency $\alpha=\sqrt[15]{7}$, the estimates are $0.4681$ and $0.4790$.

In contrast, for the two Liouville frequencies of the form \(\alpha=\sum_{j=1}^{\infty}x^{-j!}\), with \(x=6\) and \(10\), our numerical calculations yield finite-scale box-counting estimates of approximately \(0.70\), as shown in Table~\ref{tab:AMO_box-dimension}. These values are substantially larger than those obtained for the two algebraic irrational frequencies, highlighting the sensitivity of the spectral geometry to the arithmetic properties of \(\alpha\). In this context, Jitomirskaya and Zhang \cite{J-Z-2022} rigorously established that the upper box-counting dimension of the critical AMO spectrum satisfies \(\overline{\dim}_{\mathrm B}(\Sigma)=1\) whenever \(\beta(\alpha)>0\).


\begin{figure}
    \centering
    \includegraphics[width=0.7\linewidth]{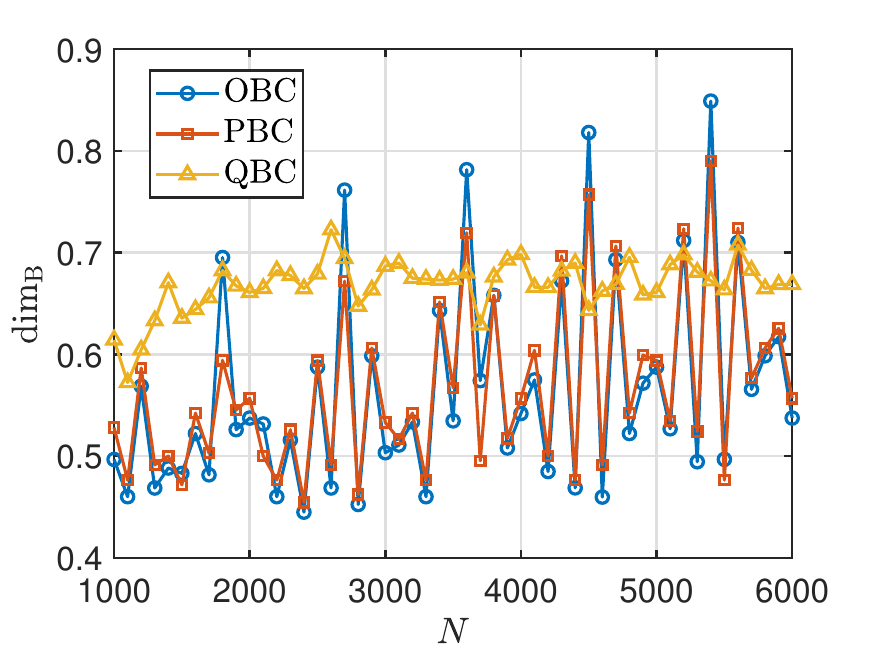}
    \caption{Finite-size box-counting dimension of the critical AMO spectrum for the Liouville frequency $\alpha=\sum_{j=1}^{\infty}6^{-j!}$ under QBC, PBC, and OBC. The QBC estimate converges smoothly to a value near $0.7$ as $N$ increases, whereas the PBC and OBC estimates oscillate strongly.}
    \label{fig:lv6_dim_B}
\end{figure}

To examine the effect of finite-size constructions on spectral geometry, we compare the box-counting estimates obtained under QBC, PBC, and OBC for the Liouville frequency \(\alpha=\sum_{j=1}^{\infty}6^{-j!}\), as shown in Fig.~\ref{fig:lv6_dim_B}.
The QBC estimate approaches a stable value near \(0.7\), whereas the PBC and OBC estimates exhibit pronounced fluctuations with increasing \(N\). These fluctuations may arise from the size-dependent rational approximation \(\alpha_N\), which alters the periodic structure of the potential as \(N\) varies. In contrast, QBC preserves the original irrational frequency, yielding more stable finite-scale estimates without restricting the system size to rational-approximation denominators.

\section{Eigenstates and Multifractal Scaling}
\label{sec:eigenstates}

In this section, we use QBC to compute the finite-size eigenstates of the AMO.
We examine the extended, critical, and localized eigenstate regimes, the
arithmetic hierarchy of the localized eigenfunctions, the multifractal scaling
of the critical states through the inverse participation ratio and the fractal
dimension $D_2$, and the convergence of the resolved eigenspaces across
different boundary conditions.

\subsection{Eigenstate Regimes and Arithmetic Hierarchy}

\begin{figure}[htbp]
    \centering

    \begin{minipage}{0.32\linewidth}
        \centering
        \textbf{Extended state}
    \end{minipage}
    \begin{minipage}{0.32\linewidth}
        \centering
        \textbf{Critical state}
    \end{minipage}
    \begin{minipage}{0.32\linewidth}
        \centering
        \textbf{Localized state}
    \end{minipage}

    \vspace{0.5em}

    \begin{subfigure}{0.32\linewidth}
        \centering
        \includegraphics[width=\linewidth]{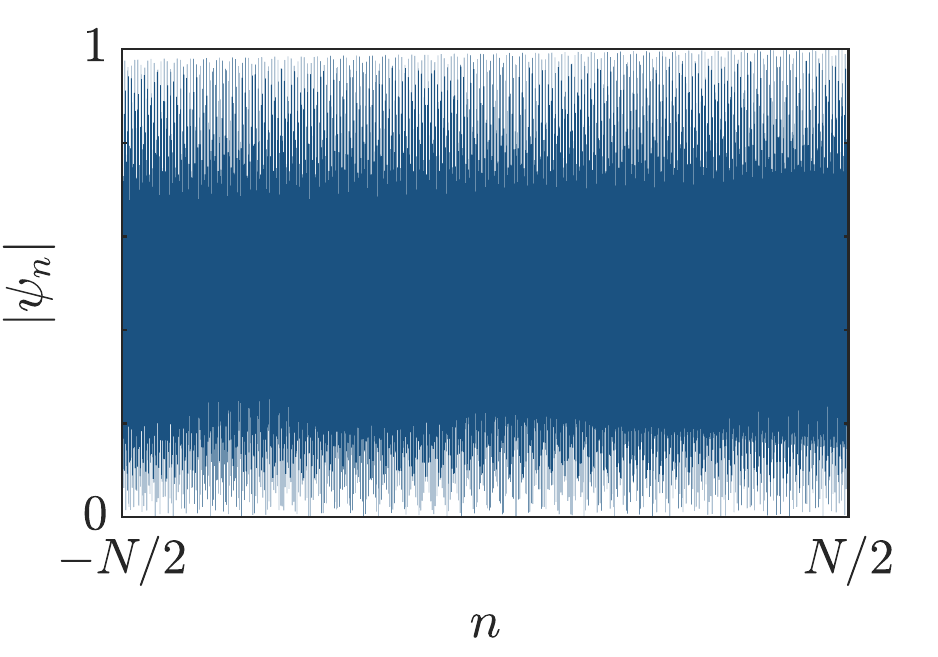}
    \end{subfigure}
    \begin{subfigure}{0.32\linewidth}
        \centering
        \includegraphics[width=\linewidth]{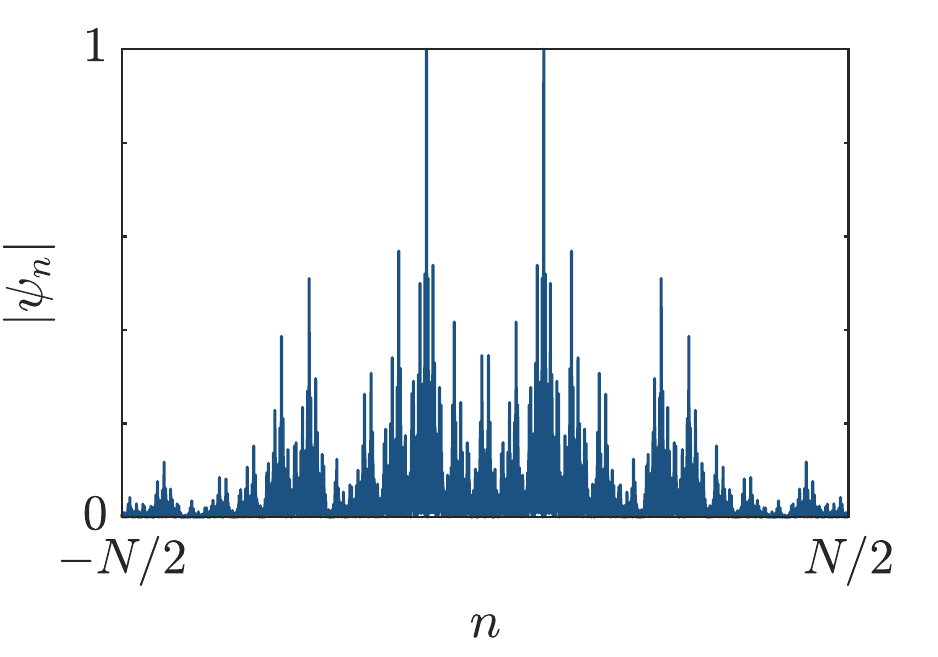}
    \end{subfigure}
    \begin{subfigure}{0.32\linewidth}
        \centering
        \includegraphics[width=\linewidth]{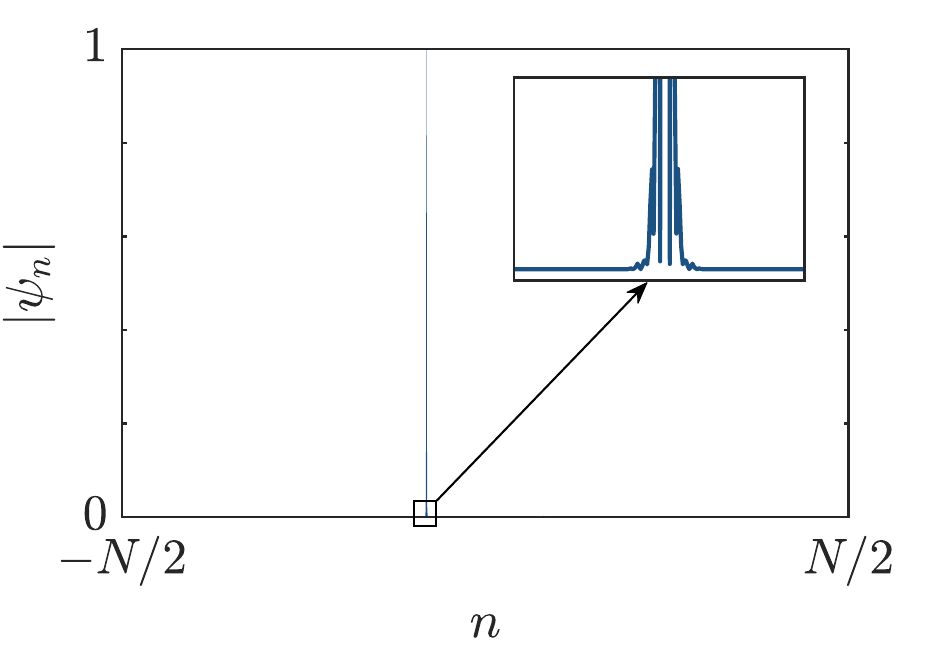}
    \end{subfigure}



    \caption{
    QBC wave functions in the extended, critical, and localized regimes
    for two irrational frequencies. The upper row corresponds to the
     $\alpha = \frac{\sqrt{5}-1}{2}$.
    From left to right, $\lambda = 0.5, 1, 1.5$, with $N = 8000$.
    }
    \label{fig:AMO_Wave_function}
\end{figure}

We present the wave functions of the AMO for different irrational frequencies. By varying the coupling strength $\lambda$ and the frequency $\alpha$, we show in Fig.~\ref{fig:AMO_Wave_function} the three characteristic eigenstate regimes of the AMO: for $|\lambda|<1$, the wave-function amplitude extends across the computational domain; at the self-dual point 
$\lambda=1$, it forms a critical state with hierarchical peaks on multiple spatial scales; and for $|\lambda|>1$, the amplitude becomes concentrated near a localization center and decays approximately exponentially away from it.

Jitomirskaya and Liu showed that the local maxima of localized almost-Mathieu
eigenfunctions exhibit a hierarchical organization governed by the
continued-fraction denominators $q_n$. 
For an eigenfunction $\psi(k)$, they introduced the two-component vector
\[
U(k)=
\begin{pmatrix}
\psi(k)\\
\psi(k-1)
\end{pmatrix},
\]
and showed that the local maxima of $\|U(k)\|$ at a given scale satisfy
\[
b_{n,a}=k_0+a q_n+O(1),
\]
where $k_0$ denotes the position of the global maximum and $b_{n,a}$ denotes
the position of a scale-$q_n$ local maximum~\cite{J-L-2018}.

\begin{figure}
    \centering
    \includegraphics[width=0.9\linewidth]{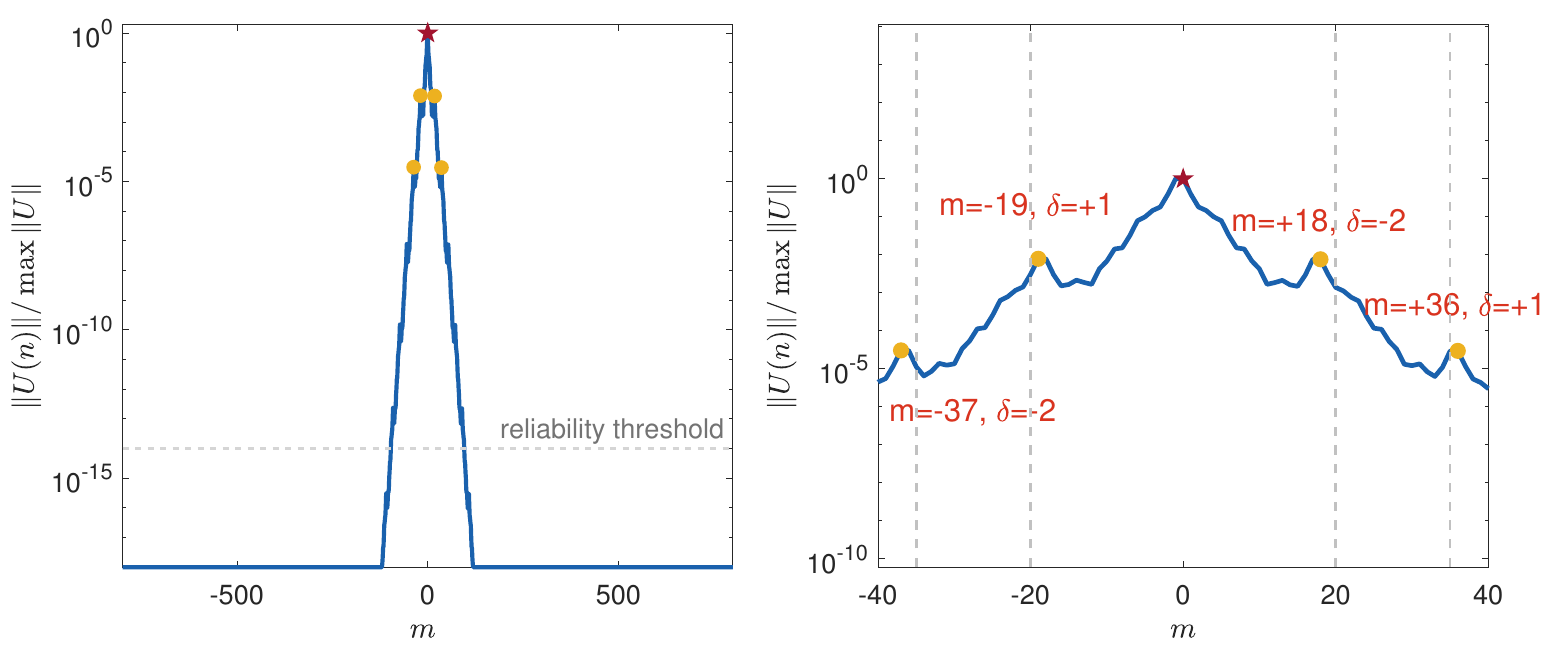}
    \caption{Finite-scale observation of the denominator-controlled local maxima structure
of a localized AMO eigenfunction under QBC.
The vertical axis shows the normalized amplitude
$\|U(n)\|/\max\limits_{n}\|U(n)\|$, where
$U(n)=(\psi(n),\psi(n-1))^{T}$.
The star indicates the global maximum $k_0$, and the yellow markers denote
the resolved local maxima.
The dashed lines indicate the predicted positions $k_0+a q_n$ with
$q_n=5$. The deviations are defined as
$\delta=b_{n,a}-(k_0+a q_n)$.}
    \label{fig:AMO_localized_verify}
\end{figure}

Numerically, we consider a localized eigenstate of the AMO with
$\alpha=\sum_{j=1}^{\infty}\frac{1}{6^{j!}}$ and $\lambda=1.5$.
The left panel demonstrates the exponential localization of the QBC eigenstate.
To investigate the arithmetic structure inside the localized envelope, we
introduce the shifted coordinate
$m=n-k_0$, so that the localization center is located at $m=0$.
In this coordinate, the hierarchical relation
$b_{n,a}=k_0+a q_n+O(1)$ is rewritten as
$$
m=a q_n+O(1).
$$

The right panel shows the magnified region around the localization center.
The dashed lines indicate the predicted positions $m=a q_n$ with $q_n=5$, and $a = \pm 7,\pm 4$, 
while the yellow markers denote the numerically resolved local maxima.
The observed displacements remain within a few lattice sites, consistent with
the $O(1)$ correction predicted by the hierarchical structure.

\subsection{Critical-State Self-Similarity and IPR Scaling}
We then analyze the self-similar properties of the wave function distribution. For a window with half-width $L_j$, we define
$$I_j=\{n\in\mathbb{Z}:|n-n_0|\leq L_j\},$$
where $n_0$ denotes the position of the selected peak. The wave function amplitude within each window is normalized by the amplitude of the dominant peak in that window:
$$\widetilde{\psi}_j(n)  = \frac{|\psi(n)|}
{\max_{m\in I_j}|\psi(m)|},
\qquad n\in I_j .$$

This normalization eliminates differences in peak amplitudes across spatial scales, allowing for a direct comparison of wave function profiles across different windows.
Since the windows have varying spatial extents, the discrete coordinates are mapped onto the unified interval $[-1, 1]$:
$$\xi_{j,n}=\frac{n-n_0}{L_j}, \qquad n\in I_j .$$
Subsequently, the corresponding normalized wave functions are plotted using the rescaled coordinates $\xi_{j,n}$ as $(\xi_{j,n}, \widetilde{\psi}_j(n))$.

\begin{figure}[htbp]
    \centering
    \begin{subfigure}{0.4\linewidth}
        \centering
        \includegraphics[width=\linewidth]{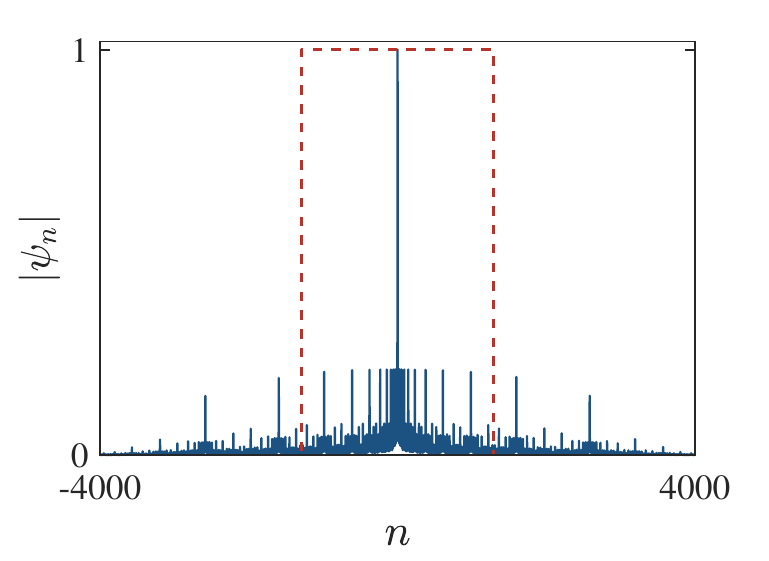}
        \subcaption{Original}
    \end{subfigure}
     \begin{subfigure}{0.4\linewidth}
        \centering
        \includegraphics[width=\linewidth]{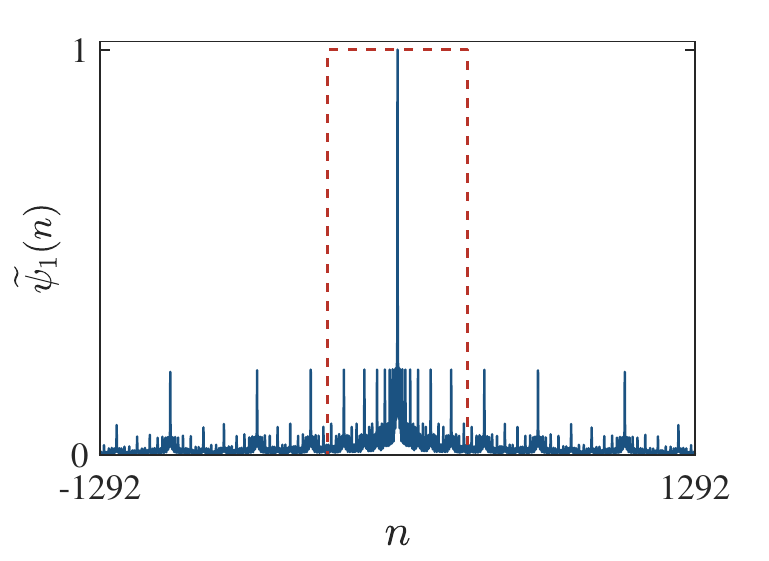}
        \subcaption{First magnification}
    \end{subfigure}

     \begin{subfigure}{0.4\linewidth}
        \centering
        \includegraphics[width=\linewidth]{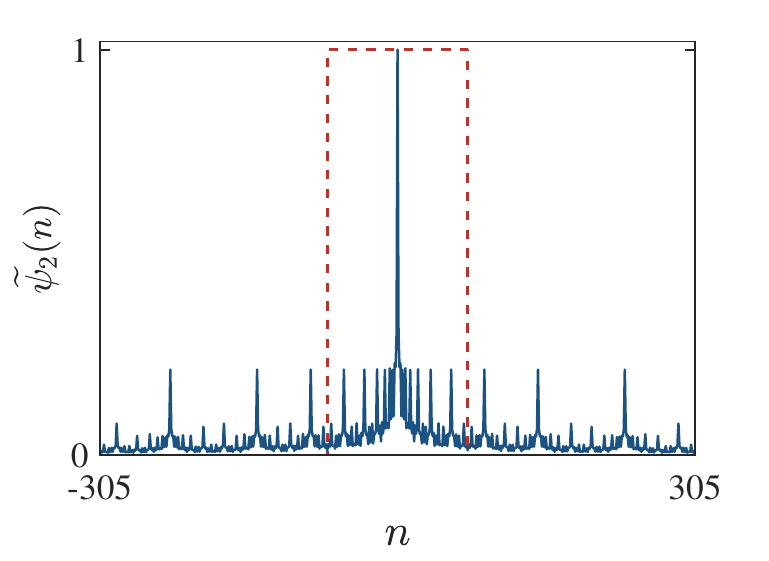}
        \subcaption{Second magnification}
    \end{subfigure}
    \begin{subfigure}{0.4\linewidth}
        \centering
        \includegraphics[width=\linewidth]{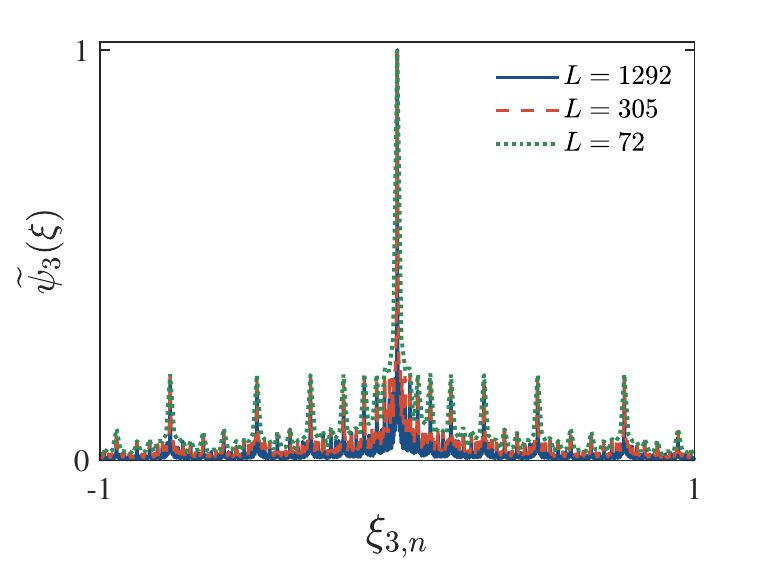}
        \subcaption{Self-similar collapse}
    \end{subfigure}
    \caption{Multiscale self-similarity of the critical AMO wave function at $\alpha = \frac{\sqrt{5}-1}{2}$, $\lambda = 1$, $N = 8000$.}
    \label{fig:AMO_Wave_function_Similarity}
\end{figure}

As shown in Figs. \ref{fig:AMO_Wave_function_Similarity}(b)-(d), the widths of the three windows are $L_1=2584$, $L_2=610$, and $L_3=144$; these widths correspond to the curves obtained through successive magnifications of the original wave function shown in Fig. \ref{fig:AMO_Wave_function_Similarity}(a). Further, Fig. \ref{fig:AMO_Wave_function_Similarity}(d) demonstrates that the normalized curves at different scales collapse onto similar structures after rescaling, providing direct numerical evidence for the multiscale organization of critical AMO wave functions.

To further quantify the multi-scale structure present in the wave function, we characterize the fractal properties of the critical eigenstates through the inverse participation ratio (IPR) and the second-order fractal dimension $D_2$.

For a normalized eigenstate $\sum\limits_n |\psi(n)|^2=1,$
we define the probability distribution
$p_n=|\psi(n)|^2$ .
In a finite system of size $N$, the generalized participation ratio is defined as
\[P_q=\sum_n p_n^q = \sum_n|\psi(n)|^{2q},\]
where $q$ is the order of the moment. For critical states with a fractal structure, the generalized participation ratio obeys a power-law scaling relation
$$P_q\sim N^{-\tau(q)},$$
where $\tau(q)$ characterizes the scaling behavior of the wave function's probability distribution with respect to the system size. The corresponding generalized fractal dimension is defined as
$$D_q=\frac{\tau(q)}{q-1},$$
serving to characterize the fractal nature of the wave function's spatial distribution at different moment orders.
Specifically, when $q=2$, the generalized participation ratio reduces to the inverse participation ratio (IPR):
$$\mathrm{IPR}=P_2 = \sum_n|\psi(n)|^4 ,$$
satisfying the relation 
\[
\mathrm{IPR}\sim N^{-D_2},
\]
where $D_2$ is the second-order fractal dimension. By analyzing the scaling of the IPR with system size $N$, one can determine the fractal dimension $D_2$ associated with the wave function.
Different types of wave functions exhibit distinct values for $D_2$:
extended states satisfy $D_2\approx 1$, localized states satisfy $D_2\approx 0$, while critical states fall in between with $0<D_2<1$, reflecting a non-trivial fractal spatial structure~\cite{W-Y-X-S-2026, M-W-A-2011}.

\begin{figure*}[!htbp]
    \centering
    \begin{minipage}{0.49\linewidth}
        \centering
        \includegraphics[width=\linewidth]{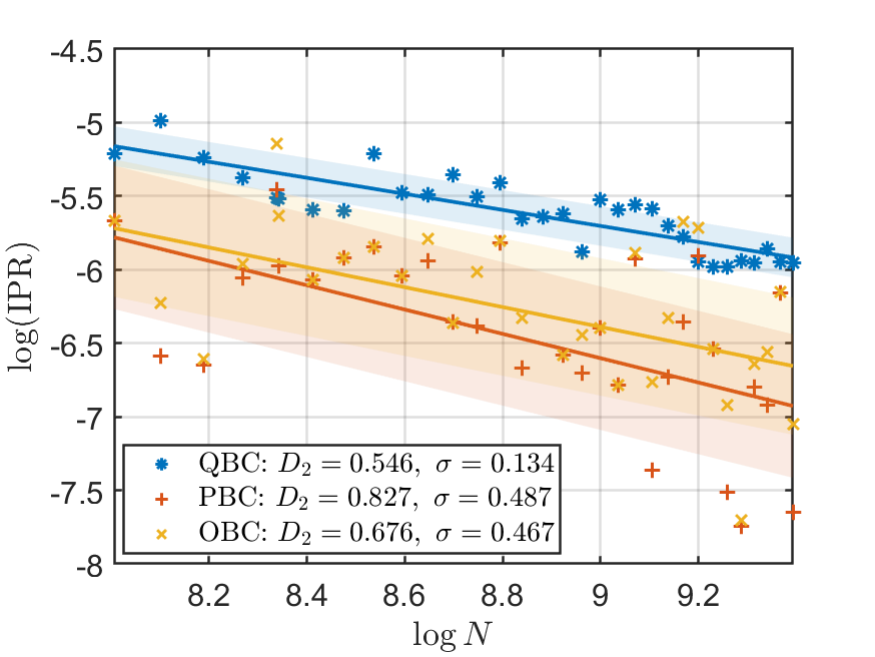}
        \subcaption*{(a) Comparison of different BCs}
    \end{minipage}
    \hfill
        \begin{minipage}{0.49\linewidth}
        \centering
        \includegraphics[width=\linewidth]{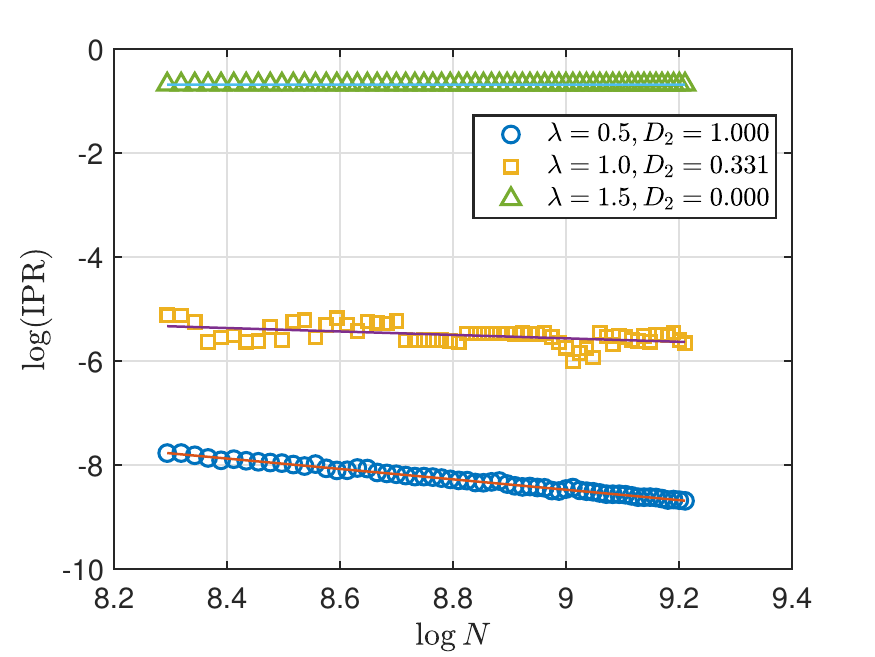}
        \subcaption*{(b) QBC results for different $\lambda$}
    \end{minipage}
    \caption{Finite-size scaling of the IPR for the AMO
with $\alpha=(\sqrt{5}-1)/2$ and system sizes
$N=4000,4100,\ldots,10000$.}
    \label{fig:AMO_QBC_IPR}
\end{figure*}

By numerically calculating $D_2$, we can further verify whether the QBC preserves the non-trivial, multi-scale wavefunction structure---determined by the irrational frequency---that is characteristic of critical quasiperiodic systems. As shown in Fig. \ref{fig:AMO_QBC_IPR}(b), the QBC calculations reveal distinct scaling behaviors across these three regions: at $\lambda=0.5$, the IPR decays roughly as $N^{-1}$ with system size $N$; at $\lambda=1.5$, the IPR remains nearly independent of system size; whereas at the self-dual point $\lambda=1$, $D_2 = 0.331$, indicating that the critical eigenstates obtained via QBC exhibit non-trivial fractal properties.

To quantify the extent of deviation from the power-law scaling fit, we define the fitting deviation as
$$r_i=\log[\mathrm{IPR}(N_i)]-\log[\mathrm{IPR}_{\mathrm{fit}}(N_i)], $$
and characterize its fluctuations using the standard deviation 
$$\sigma=\operatorname{std}(r_i) = \sqrt{\frac{1}{M-1}\sum\limits_{i = 1}^M (r_i-\bar{r})^2 },$$ 
where $M$ is the number of system sizes considered and $\bar{r} = \frac{1}{M}\sum\limits_{i = 1}^M r_i$. A smaller value of $\sigma$ indicates that, within the range of system sizes examined, the variation of IPR with system size remains consistent across different values of $L$, signifying more stable power-law scaling behavior.

Fig.~\ref{fig:AMO_QBC_IPR}(a) further compares the IPR scaling behavior of the critical AMO model under QBC, PBC, and OBC. For PBC and OBC, the irrational frequency must be replaced by the system-size-dependent rational approximation \(\alpha_N\) defined in Eq.~\eqref{eq:alpha_N},
which introduces Diophantine errors. Consequently, the extracted IPR exhibits more pronounced fluctuations as the system size varies. In contrast, QBC directly retains the original irrational frequency, thereby demonstrating smoother scaling characteristics and smaller deviations from power-law fitting. This indicates that QBC is capable of more stably revealing the fractal scaling properties of critical quasiperiodic eigenstates.

\subsection{Global Eigenspace Convergence}
The pronounced oscillations of the PBC and OBC results in Fig.~\ref{fig:AMO_QBC_IPR} make a state-by-state comparison between different system sizes unreliable. Indeed, finite-size eigenvalues in a continuous or singular-continuous spectral regime do not possess a natural one-to-one correspondence. We therefore examine whether the eigenspaces resolved over the full spectrum approach those of a numerical reference calculation as $N$ increases. In the following comparison, the reference size is fixed at $N_{\rm ref}=5000$, whereas $N<N_{\rm ref}$ is increased gradually towards $N_{\rm ref}$.

We first partition the reference spectrum into $M$ energy windows $I_m$, $m=1,\ldots,M$. For each window, the eigenstates of the size-$N$ and reference systems define the energy-resolved eigenspaces
\begin{equation}
\mathcal S_N^{(m)}=\operatorname{span}\left\{\psi_j^{(N)}:E_j^{(N)}\in I_m\right\},\qquad
\mathcal S_{\rm ref}^{(m)}=\operatorname{span}\left\{\psi_j^{\rm ref}:E_j^{\rm ref}\in I_m\right\}.
\end{equation}
Because the two calculations have different spatial dimensions, each size-$N$ eigenvector is embedded into $\mathbb C^{N_{\rm ref}}$ by retaining its components on $\Omega_N$ and padding the sites in $\Omega_{\rm ref}\setminus\Omega_N$ with zeros. After QR orthogonalization, let $Q_{N,m}$ and $Q_{{\rm ref},m}$ denote orthonormal basis matrices for the two embedded eigenspaces. Their orthogonal projectors are
\begin{equation}
P_{N,m}=Q_{N,m}Q_{N,m}^{*},\qquad
P_{{\rm ref},m}=Q_{{\rm ref},m}Q_{{\rm ref},m}^{*}.
\end{equation}
We then define the normalized global eigenspace error as
\begin{equation}
\Delta(N)=
\bigg(\dfrac{\sum\limits_{m=1}^{M}
\Vert P_{N,m}-P_{{\rm ref},m}\Vert_{F}^{2}}
{N+N_{\rm ref}}\bigg)^{1/2},
\label{eq:global_eigenspace_error}
\end{equation}
where $\|\cdot\|_F$ denotes the Frobenius norm, and the normalization ensures $0\leq\Delta\leq1$. Since the energy windows cover the full spectrum, $\sum_{m}\operatorname{Tr}(P_{N,m})=N$ and $\sum_{m}\operatorname{Tr}(P_{{\rm ref},m})=N_{\rm ref}$, so Eq.~\eqref{eq:global_eigenspace_error} becomes $\Delta^2(N)=1-\frac{2N}{N+N_{\rm ref}}F(N)$, with the normalized subspace overlap
\begin{equation}
F(N)=\frac{1}{N}\sum_{m=1}^{M}\operatorname{Tr}\bigl(P_{N,m}P_{{\rm ref},m}\bigr)\in[0,1].
\label{eq:subspace_overlap}
\end{equation}
This separates the error into a dimension mismatch and an angle mismatch,
\begin{equation}
\Delta^2(N)=\underbrace{\frac{N_{\rm ref}-N}{N+N_{\rm ref}}}_{\text{dimension mismatch}}+\underbrace{\frac{2N}{N+N_{\rm ref}}\bigl(1-F(N)\bigr)}_{\text{angle mismatch}} .
\label{eq:two_terms}
\end{equation}
The first term is nonzero only because the two systems carry different numbers of states and vanishes at $N=N_{\rm ref}$; the second measures the angular misalignment of the eigenspaces.

\begin{figure}[htbp]
    \centering
    \begin{subfigure}{0.45\linewidth}
        \centering
        \includegraphics[width=\linewidth]{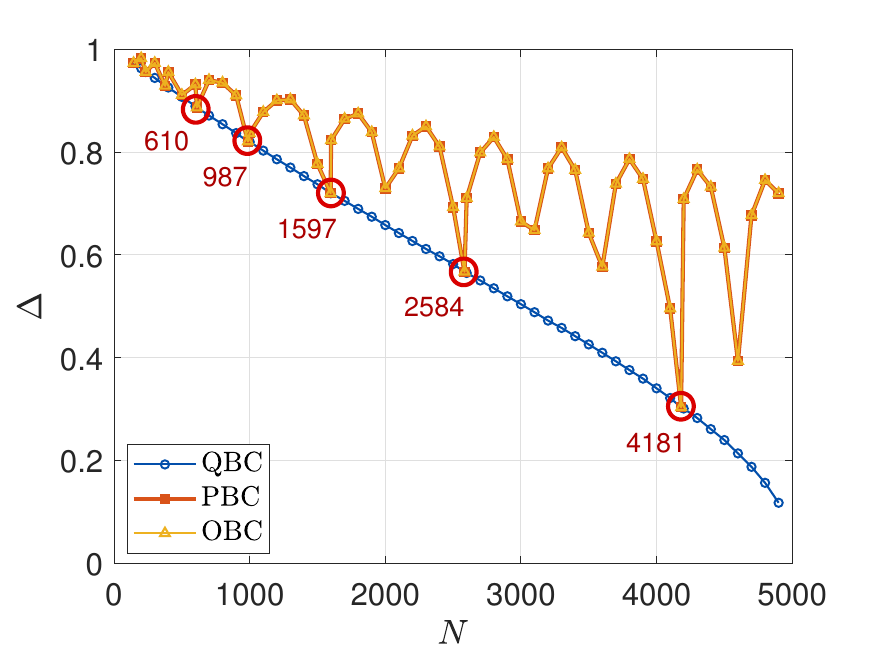}
        \subcaption*{(a)}
    \end{subfigure}
    \begin{subfigure}{0.45\linewidth}
        \centering
        \includegraphics[width=\linewidth]{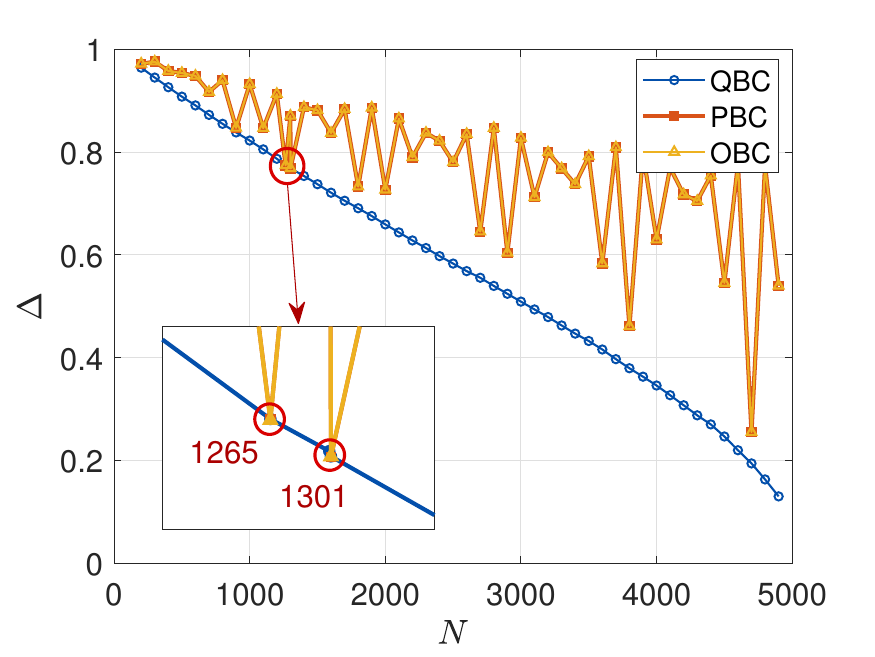}
        \subcaption*{(b)}
    \end{subfigure}
    \caption{Normalized global eigenspace error $\Delta$ for the AMO under QBC, PBC, and OBC, for (a) the golden-mean frequency $\alpha=(\sqrt{5}-1)/2$ and (b) the Liouville frequency $\alpha=\sum_{j=1}^{\infty}6^{-j!}$. The reference calculation uses $N_{\rm ref}=5000$. Red circles mark the continued-fraction denominators $q_k$, where the PBC and OBC errors drop to the QBC level.}
    \label{fig:AMO_Wave_Compare}
\end{figure}

Fig.~\ref{fig:AMO_Wave_Compare} compares the global eigenspace errors under QBC, PBC, and OBC for (a) the golden-mean frequency \(\alpha=(\sqrt5-1)/2\) and (b) the Liouville frequency \(\alpha=\sum_{j=1}^{\infty}6^{-j!}\). In both cases, the QBC error decreases smoothly towards zero as \(N\) approaches \(N_{\rm ref}=5000\), whereas the PBC and OBC errors exhibit pronounced oscillations. The monotonically decreasing size-mismatch term provides the overall downward trend, while fluctuations in the eigenspace overlap \(F(N)\) account for the oscillatory behavior. For PBC and OBC, the size-dependent rational approximation \(\alpha_N\) leads to irregular variations in \(F(N)\). Notably, their errors approach the QBC level at the continued-fraction denominators \(q_k=610,\,987,\,1597,\,2584,\,4181\) in (a) and \(q_k=1265,\,1301\) in (b), but increase again away from these sizes. In contrast, QBC preserves the original irrational frequency, yielding a smoother overlap and more stable finite-size eigenspace convergence without restricting \(N\) to the best-approximation denominators.

\section{Dynamical Evolution}
\label{sec:dynamical}
In this section, we use QBC to study the wave-packet dynamics of the AMO.
We examine the finite-size consistency of the evolution, the successive domain enlargement
strategy, and the wave-packet spreading across transport regimes.

\subsection{Finite-size consistency of QBC dynamics}
The wave function evolves according to the time-dependent Schr\"odinger equation with $\hbar=1$,
\begin{equation}
    \mathrm{i}\frac{\mathrm{d}}{\mathrm{d}t}\psi(t)=H\psi(t),
    \qquad
    \psi(t)=\exp(-\mathrm{i}Ht)\psi(0).
    \label{eq:AMO_time_evolution}
\end{equation}
The initial state is chosen as a Gaussian wave packet centered at $j_0$ with width $a=5$,
\begin{equation}
    \psi_j(0) = (\sqrt{\pi}a)^{-1/2} e^{-(j-j_0)^2/{2a^2}}.
    \label{eq:AMO_initial_wavepacket}
\end{equation}

To measure the spreading of the wave packet, we use the root-mean-square
displacement from the center 
\begin{equation}
    W(t)=\left[\sum_{j=1}^{N}(j-j_0)^2|\psi_j(t)|^2\right]^{1/2}.
    \label{eq:AMO_wavepacket_width}
\end{equation}
Its long-time growth follows a power law
\begin{equation}
    W(t)\sim t^{\kappa},
    \label{eq:AMO_spreading_law}
\end{equation}
where \(\kappa\) is the spreading exponent. Here \(\kappa\simeq0\) means
localization, \(0<\kappa<1\) means anomalous sub-ballistic spreading in the
critical regime, and \(\kappa\simeq1\) means ballistic spreading in the
extended regime \cite{W-A-1994}.

We now establish the finite-size consistency of the QBC dynamics before
boundary effects appear. We use the same finite domain as in Section 3.2:
\begin{equation}
\Omega_L=\{n_-(L),\ldots,n_+(L)\},\qquad
n_-(L)=\lfloor-L/2\rfloor+1,\qquad
n_+(L)=\lfloor L/2\rfloor.
\end{equation}
Take two nested domains \(\Omega_{L_1}\subset\Omega_{L_2}\),
\(L_1<L_2\). They use the same global lattice labels, so the potentials
agree on \(\Omega_{L_1}\). On each domain we construct the QBC Hamiltonian
of Section 3.2, denoted \(H_{L_1}^{\mathrm{QBC}}\) and
\(H_{L_2}^{\mathrm{QBC}}\).
To compare the two domains, we place the small-domain wave function into the
large domain by zero extension. This defines the isometric embedding
\begin{equation}
I_{12}:\ell^2(\Omega_{L_1})\longrightarrow\ell^2(\Omega_{L_2}),
\label{eq:AMO_dynamical_embedding}
\end{equation}
which keeps the values on \(\Omega_{L_1}\) and sets the remaining sites of
\(\Omega_{L_2}\) to zero.
The difference between the two Hamiltonians is defined as the cross-size defect
\begin{equation}
\mathcal D_{21}
:=H_{L_2}^{\mathrm{QBC}}I_{12}
-I_{12}H_{L_1}^{\mathrm{QBC}}.
\label{eq:AMO_cross_size_defect}
\end{equation}
This operator measures how far the two finite Hamiltonians are from being
compatible. It vanishes except near the boundary of the small domain. At
the boundary, the large domain uses real hopping to sites outside the small
domain, whereas the small domain uses QBC interpolation in place of those
sites.

We next separate the physical hopping across the boundary from the QBC
interpolation error. Let the boundary layer be the band of width \(w\ge1\)
at each end of the small domain,
\begin{equation}
\Gamma_{L_1}
=\bigl\{n_-(L_1),\dots,n_-(L_1)+w-1\bigr\}
\cup
\bigl\{n_+(L_1)-w+1,\dots,n_+(L_1)\bigr\},
\label{eq:AMO_boundary_layer}
\end{equation}
and let \(P_{\Gamma_{L_1}}\) be the orthogonal projection onto this layer.

For the nearest-neighbor AMO, only the two outermost sites of
\(\Omega_{L_1}\) can hop to an exterior site.  The physical cross-boundary
hopping is therefore the operator
\(\mathcal B_{21}:\ell^2(\Omega_{L_1})\to\ell^2(\Omega_{L_2})\) defined by
\begin{equation}
\bigl(\mathcal B_{21}\psi\bigr)(n)
=
\begin{cases}
\psi\bigl(n_-(L_1)\bigr), & n=n_-(L_1)-1,\\[2pt]
\psi\bigl(n_+(L_1)\bigr), & n=n_+(L_1)+1,\\[2pt]
0, & \text{otherwise},
\end{cases}
\qquad n\in\Omega_{L_2}.
\label{eq:AMO_boundary_hopping}
\end{equation}
It acts only on the boundary layer \(\Gamma_{L_1}\), and
\(\|\mathcal B_{21}\|=1\).  Removing this physical part from the defect
leaves the QBC interpolation error:
\begin{equation}
\mathcal R_{21}
:=\mathcal D_{21}-\mathcal B_{21}P_{\Gamma_{L_1}}.
\label{eq:AMO_residual_QBC_defect}
\end{equation}

For a fixed observation time \(T\), we measure three quantities:
\begin{equation}
\begin{aligned}
\varepsilon_{L_1}(T)
&:=\sup_{0\le s\le T}
  \|P_{\Gamma_{L_1}}\psi_{L_1}(s)\|,\\
\eta_{21}(T)
&:=\sup_{0\le s\le T}
  \|\mathcal R_{21}\psi_{L_1}(s)\|,\\
M_{L_2}(T)
&:=\sup_{0\le\tau\le T}
  \|e^{-\mathrm{i}H_{L_2}^{\mathrm{QBC}}\tau}\|.
\end{aligned}
\label{eq:AMO_dynamical_stability_parameters}
\end{equation}
Here \(\varepsilon_{L_1}\) measures how much the wave packet reaches the
boundary layer, \(\eta_{21}\) is the largest interpolation error acting on
the state, and \(M_{L_2}\) is the largest norm of the large-domain
propagator. The initial difference between the two domains is
\begin{equation}
\delta_{21}:=\|\psi_{L_2}(0)-I_{12}\psi_{L_1}(0)\|.
\label{eq:AMO_initial_embedding_error}
\end{equation}


\begin{thm}
\label{thm:AMO_QBC_dynamical_stability}
Let $\psi_{L_1}(t)$ and $\psi_{L_2}(t)$ solve the QBC time-dependent
Schr\"odinger equation on $\Omega_{L_1}$ and $\Omega_{L_2}$ with
$L_1<L_2$, and let $\varepsilon_{L_1}(T)$, $\eta_{21}(T)$, and
$M_{L_2}(T)$ be defined as in
Eq.~\eqref{eq:AMO_dynamical_stability_parameters}, with $\delta_{21}$ given
by Eq.~\eqref{eq:AMO_initial_embedding_error}. Then, for every
$0\le t\le T$,
\begin{equation}
\begin{aligned}
    \|\psi_{L_2}(t)-I_{12}\psi_{L_1}(t)\|
    \le M_{L_2}(T)
    \bigl[\delta_{21}
    +t\bigl(\varepsilon_{L_1}(T)
    +\eta_{21}(T)\bigr)\bigr].
\end{aligned}
    \label{eq:AMO_QBC_dynamical_stability_bound}
\end{equation}
In particular, if the initial data satisfy
$\psi_{L_2}(0)=I_{12}\psi_{L_1}(0)$, then
\begin{equation}
    \sup_{0\le t\le T}
    \|\psi_{L_2}(t)-I_{12}\psi_{L_1}(t)\|
    \le
    M_{L_2}(T)T
    \bigl(\varepsilon_{L_1}(T)+\eta_{21}(T)\bigr).
    \label{eq:AMO_QBC_uniform_dynamical_stability_bound}
\end{equation}
\end{thm}

\begin{proof}
Let $\Delta(t):=\psi_{L_2}(t)-I_{12}\psi_{L_1}(t)$.
Using the two evolution equations and
Eq.~\eqref{eq:AMO_cross_size_defect}, we obtain
\begin{equation*}
    \mathrm{i}\,\partial_t\Delta(t)
    =H_{L_2}^{\mathrm{QBC}}\Delta(t)
    +\mathcal D_{21}\psi_{L_1}(t).
\end{equation*}
Duhamel's formula therefore gives
\begin{equation*}
\begin{aligned}
    \Delta(t)
    ={}&e^{-\mathrm{i}H_{L_2}^{\mathrm{QBC}}t}\Delta(0)\\
    &-\mathrm{i}\int_0^t
    e^{-\mathrm{i}H_{L_2}^{\mathrm{QBC}}(t-s)}
    \mathcal D_{21}\psi_{L_1}(s)\,\mathrm{d}s.
\end{aligned}
\end{equation*}
By the definition of $\mathcal R_{21}$ in
Eq.~\eqref{eq:AMO_residual_QBC_defect} and the fact that
$\|\mathcal B_{21}\|=1$ (see
Eq.~\eqref{eq:AMO_boundary_hopping}),
\begin{equation*}
\begin{aligned}
    \|\mathcal D_{21}\psi_{L_1}(s)\|
    &\le
    \|\mathcal B_{21}\|
    \|P_{\Gamma_{L_1}}\psi_{L_1}(s)\|
    +\|\mathcal R_{21}\psi_{L_1}(s)\|\\
    &\le \varepsilon_{L_1}(T)+\eta_{21}(T).
\end{aligned}
\end{equation*}
Taking norms in the Duhamel formula, using $0\le t-s\le T$, and applying the
definition of $M_{L_2}(T)$, we obtain
\begin{equation*}
\begin{aligned}
    \|\Delta(t)\|
    &\le M_{L_2}(T)\|\Delta(0)\|
    +M_{L_2}(T)\int_0^t
    \|\mathcal D_{21}\psi_{L_1}(s)\|\,\mathrm{d}s\\
    &\le M_{L_2}(T)
    \bigl[\delta_{21}
    +t\bigl(\varepsilon_{L_1}(T)
    +\eta_{21}(T)\bigr)\bigr],
\end{aligned}
\end{equation*}
which proves Eq.~\eqref{eq:AMO_QBC_dynamical_stability_bound}.  If
$\psi_{L_2}(0)=I_{12}\psi_{L_1}(0)$, then $\Delta(0)=0$.  Taking the
supremum over $0\le t\le T$ yields
Eq.~\eqref{eq:AMO_QBC_uniform_dynamical_stability_bound}.
\end{proof}

Theorem~\ref{thm:AMO_QBC_dynamical_stability} also controls the observable
in Eq.~\eqref{eq:AMO_wavepacket_width}.  Let $X_{L_j}$ be the position
operator $(X_{L_j}u)_n=(n-j_0)u_n$.  The use of common global lattice labels
implies $X_{L_2}I_{12}=I_{12}X_{L_1}$.  With
\begin{equation*}
    \rho_{L_2}:=\max_{n\in\Omega_{L_2}}|n-j_0|,
\end{equation*}
the reverse triangle inequality yields
\begin{equation}
\begin{aligned}
    |W_{L_2}(t)-W_{L_1}(t)|
    &\le \|X_{L_2}
    (\psi_{L_2}(t)-I_{12}\psi_{L_1}(t))\|\\
    &\le \rho_{L_2}M_{L_2}(T)
    \bigl[\delta_{21}
    +t\bigl(\varepsilon_{L_1}(T)
    +\eta_{21}(T)\bigr)\bigr].
\end{aligned}
    \label{eq:AMO_QBC_width_stability_bound}
\end{equation}
\begin{remark}
Fix $T>0$ and two nested domains $\Omega_{L_1}\subset\Omega_{L_2}$ with
$L_1<L_2$.  Assume a consistent initialization, so that $\delta_{21}=0$,
uniform stability of the propagators on $[0,T]$,
\begin{equation*}
    \sup_{L_2}M_{L_2}(T)\le C_T<\infty,
\end{equation*}
and decay of the boundary and interpolation contributions,
\begin{equation*}
    \varepsilon_{L_1}(T)+\eta_{21}(T)\longrightarrow0,
    \qquad L_1\to\infty,~~L_2=L_2(L_1)>L_1,~~L_2\to\infty.
\end{equation*}
Here $\varepsilon_{L_1}$ is governed by the finite propagation speed and
$\eta_{21}$ by the QBC orbit-covering error
Eq.~\eqref{eq:qbc-covering-radius}.  Then
Theorem~\ref{thm:AMO_QBC_dynamical_stability} yields
\begin{equation*}
    \sup_{0\le t\le T}
    \|\psi_{L_2}(t)-I_{12}\psi_{L_1}(t)\|
    \le C_TT\bigl(\varepsilon_{L_1}(T)+\eta_{21}(T)\bigr)
    \longrightarrow0,
\end{equation*}
hence the finite-size QBC dynamics is Cauchy as the domain grows.  If in
addition the stronger condition
\begin{equation*}
    \rho_{L_2}M_{L_2}(T)\,T\bigl(\varepsilon_{L_1}(T)+\eta_{21}(T)\bigr)
    \longrightarrow0
\end{equation*}
holds, then the width bound
Eq.~\eqref{eq:AMO_QBC_width_stability_bound} gives
\begin{equation*}
    \sup_{0\le t\le T}|W_{L_2}(t)-W_{L_1}(t)|\longrightarrow0.
\end{equation*}
Here \(\varepsilon_{L_1}\) is the boundary probability used in
the successive domain enlargement strategy described in Section~6.2. It gives a computable criterion for enlarging the domain when it approaches the tolerance.
\end{remark}

We first compare the dynamical consistency between two fixed computational
domains under PBC, OBC, and QBC. The computational cost is characterized by
the CPU time and the additional peak memory usage, while the finite-size
discrepancy is measured by the wave-function error
\begin{equation}
E_{\psi}
=
\max_{0\le t\le T}
\left\|
\psi_{N_2}(t)-I_{N_1\to N_2}\psi_{N_1}(t)
\right\|_2,
\end{equation}
and the maximum absolute deviation of the wave-packet width
\begin{equation}
E_W
=
\max_{0\le t\le T}
\left|
W_{N_2}(t)-W_{N_1}(t)
\right|.
\end{equation}
Here, $I_{N_1\to N_2}$ denotes the zero extension from
$\Omega_{N_1}$ to $\Omega_{N_2}$ that preserves the physical lattice
indices, i.e.,
\begin{equation}
\bigl(I_{N_1\to N_2}\psi_{N_1}\bigr)_j
=
\begin{cases}
(\psi_{N_1})_j, & j\in\Omega_{N_1},\\
0, & j\in\Omega_{N_2}\setminus\Omega_{N_1}.
\end{cases}
\end{equation}
The corresponding results for $N_1=15000$, $N_2=100000$, and $T=2000$
are summarized in Table~\ref{tab:dynamics_consistency}.

\begin{table}[htbp]
\centering
\caption{Computational cost and finite-size consistency of the wave packet dynamics under three boundary conditions for
$N_1=15000$, $N_2=100000$, and $0\le t\le T$ with $T = 2000$. 
}
\label{tab:dynamics_consistency}
\small
\setlength{\tabcolsep}{3pt}
\renewcommand{\arraystretch}{1.12}
\begin{tabular}{
    c
    c
    S[table-format=3.2]
    S[table-format=3.2]
    S[table-format=2.2]
    S[table-format=2.2]
    c
    c
}
\toprule
$\alpha$ & BCs
& \multicolumn{2}{c}{CPU (s)}
& \multicolumn{2}{c}{Peak memory (MiB)}
& \multicolumn{2}{c}{Finite-size discrepancy}
\\
\cmidrule(lr){3-4}\cmidrule(lr){5-6}\cmidrule(lr){7-8}
& & {$N_1$} & {$N_2$} & {$N_1$} & {$N_2$} & {$E_\psi$} & {$E_W$}
\\
\midrule
\multirow{3}{*}{$\dfrac{\sqrt{5}-1}{2}$}
& PBC & 7.80  & 167.56 & 8.16 & 27.11 & $3.18\times10^{-1}$  & $1.40$ \\
& OBC & 9.58  & 123.41 & 8.64 & 31.46 & $3.18\times10^{-1}$  & $1.40$ \\
& QBC & 10.13 & 113.75 & 9.35 & 29.98 & $2.41\times10^{-12}$ & $1.14\times10^{-12}$ \\
\midrule
\multirow{3}{*}{$\sqrt[15]{7}$}
& PBC & 9.77 & 156.11 & 8.68 & 27.95 & $2.00\times10^{-1}$  & $9.90\times10^{-1}$ \\
& OBC & 8.03 & 106.81 & 8.78 & 29.36 & $2.00\times10^{-1}$  & $9.90\times10^{-1}$ \\
& QBC & 8.20 & 110.45 & 8.38 & 27.40 & $6.90\times10^{-13}$ & $2.51\times10^{-12}$ \\
\midrule
\multirow{3}{*}{$\displaystyle\sum_{j=1}^{\infty}6^{-j!}$}
& PBC & 8.78 & 159.23 & 8.52 & 28.50 & $7.53\times10^{-2}$  & $8.12\times10^{-1}$ \\
& OBC & 7.22 & 113.75 & 7.90 & 29.86 & $7.53\times10^{-2}$  & $8.12\times10^{-1}$ \\
& QBC & 8.06 & 106.28 & 8.61 & 29.00 & $5.37\times10^{-13}$ & $2.32\times10^{-12}$ \\
\midrule
\multirow{3}{*}{$\displaystyle\sum_{j=1}^{\infty}10^{-j!}$}
& PBC & 8.63  & 140.11 & 8.96 & 28.89 & $9.31\times10^{-13}$ & $7.16\times10^{-12}$ \\
& OBC & 7.28  & 106.97 & 8.50 & 28.25 & $9.31\times10^{-13}$ & $7.90\times10^{-12}$ \\
& QBC & 10.58 & 128.02 & 9.38 & 31.90 & $8.86\times10^{-13}$ & $7.86\times10^{-12}$
\\
\bottomrule
\end{tabular}
\end{table}

As shown in Table~\ref{tab:dynamics_consistency}, QBC gives almost the same dynamical results on the small and large computational domains. For all frequencies, both $E_{\psi}$ and $E_{W}$ are of order $10^{-12}$ or smaller. In contrast, for most of the frequencies, PBC and OBC show much larger finite-size differences. These differences can reach values of order $10^{-1}$ or larger. At the same time, over the same evolution interval, the calculation on the smaller domain needs much less CPU time and peak memory than the calculation on the larger domain. Thus, the computational cost can be substantially reduced by enlarging the computational domain only when necessary.

This makes QBC naturally suitable for a successive domain enlargement strategy. Because QBC retains the same irrational frequency regardless of the computational size, it avoids the size-dependent Diophantine approximation error. The computational domain can therefore be enlarged during long-time wave-packet evolution without altering the wave function information.

\subsection{Successive Domain Enlargement Algorithm}

QBC keeps the irrational frequency, so the domain can be enlarged without
rational approximation, while Theorem~\ref{thm:AMO_QBC_dynamical_stability}
guarantees consistent dynamics before boundary effects and gives an error
criterion for enlarging the domain. We therefore propose the successive domain enlargement algorithm in Algorithm~\ref{alg:adaptive_qbc}. The evolution starts on a small computational domain. At each time step, we compute the wave-packet probability in the boundary region. If this boundary probability is larger than a given tolerance, we enlarge the domain on both sides. Then we put the current state into the enlarged domain by zero extension. We rebuild the QBC Hamiltonian with the same irrational frequency. Then the evolution continues on the enlarged domain.

\begin{algorithm}[htbp]
\caption{Successive Domain Enlargement Algorithm.}
\label{alg:adaptive_qbc}
\begin{algorithmic}[1]
\REQUIRE Initial state $\psi(0)$, initial size $N_0$, increment $\Delta N$,
monitoring times $\{t_k\}_{k=0}^{K}$, boundary width $w$, and tolerance $\tau$
\ENSURE Wave packet width $W(t_k)$ and computational size $N(t_k)$
\STATE Set $N\gets N_0$ and construct $H_N^{\mathrm{QBC}}(\alpha,\lambda)$
\FOR{$k=1,\ldots,K$}
    \STATE Evolve $\psi_N(t_{k-1})$ to $\psi_N(t_k)$ on the current domain
    \STATE Compute the boundary probability
    \[
        p_{\Gamma}(t_k)
        =\sum_{j\in\Gamma_N}\left|\psi_{N,j}(t_k)\right|^2
    \]
    \WHILE{$p_{\Gamma}(t_k)>\tau$}
        \STATE Set $N_{\mathrm{old}}\gets N$ and
        $N\gets N+\Delta N$
        \STATE Embed the state by
        $\psi_N(t_k)\gets I_{N_{\mathrm{old}}\to N}
        \psi_{N_{\mathrm{old}}}(t_k)$
        \STATE Reconstruct $H_N^{\mathrm{QBC}}(\alpha,\lambda)$
        using the same irrational frequency $\alpha$
        \STATE Recompute the boundary probability on the enlarged domain
    \ENDWHILE
    \STATE Record $W(t_k)$ and $N(t_k)$
\ENDFOR
\end{algorithmic}
\end{algorithm}

Here we set
$\alpha=(\sqrt{5}-1)/2$ and compute the wave packet dynamics up to
$T=30000$. The successive domain enlargement calculation starts with $N=5000$ and increases
the computational size by $1000$ whenever the boundary probability mass
exceeds the prescribed tolerance $\tau$. For reference, we perform a
fixed-domain QBC calculation with $N=100000$ over the same time interval.

\begin{figure*}[htbp]
    \centering
\includegraphics[width=0.9\linewidth]{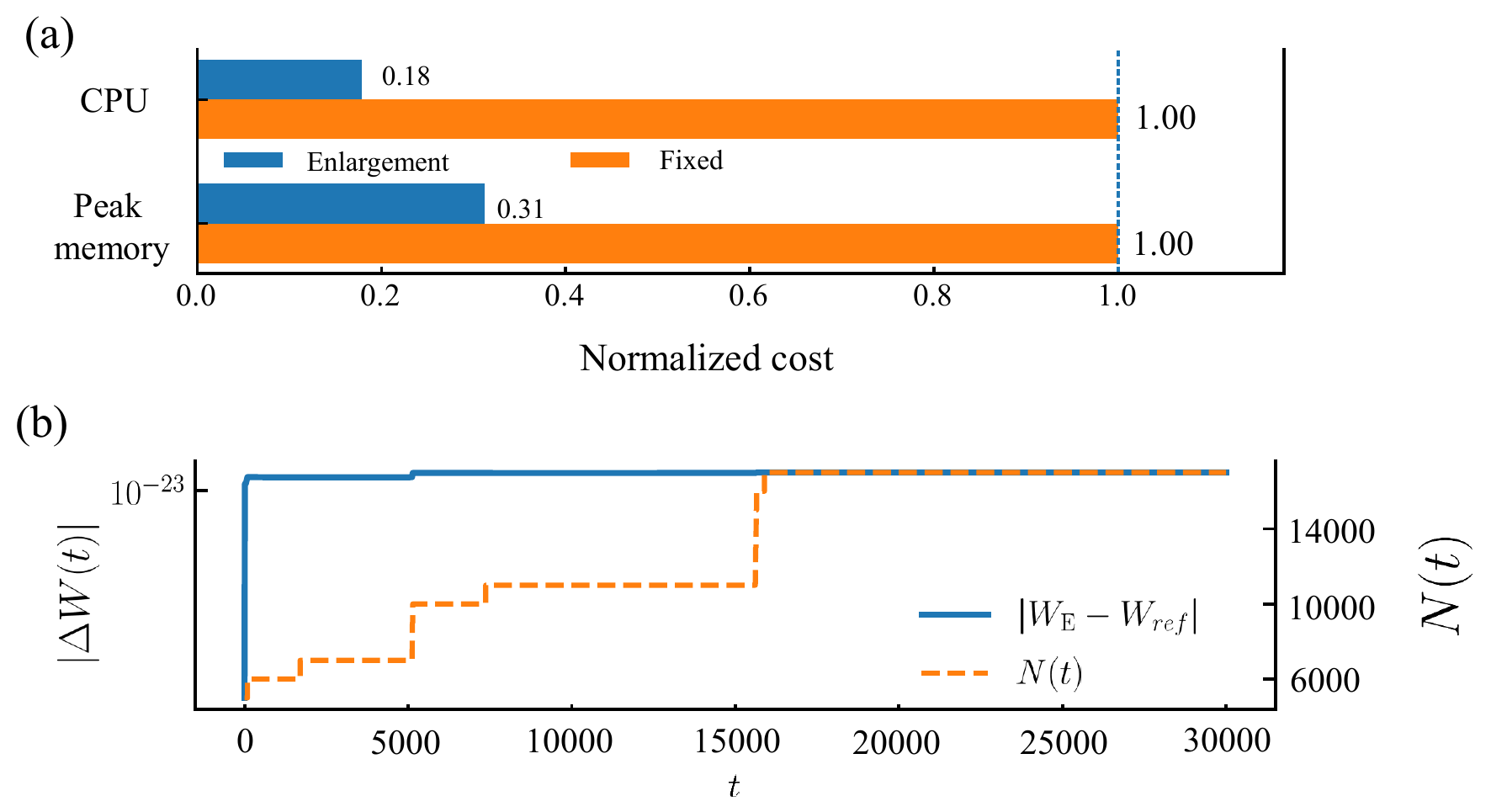}
\caption{Successive domain enlargement dynamics based on QBC and computational cost.}
    \label{fig:AMO_QBC_Evlof_Compare}
\end{figure*}

Fig.~\ref{fig:AMO_QBC_Evlof_Compare} compares the successive domain enlargement calculation with the fixed large-domain reference. Panel (a) shows the normalized CPU time and peak memory. The successive domain enlargement calculation needs only $0.18$ times the CPU time and $0.31$ times the peak memory of the fixed calculation. Panel (b) shows the pointwise error in the wave-packet width,
\[
|\Delta W(t)|=|W_{\mathrm{enl}}(t)-W_{\mathrm{ref}}(t)|,
\]
together with the time-dependent computational size $N(t)$. The computational domain grows step by step as the wave packet spreads. The width error stays at the level of $10^{-23}$ throughout the evolution. This shows that the successive domain enlargement strategy greatly reduces the computational cost without losing the accuracy of the long-time dynamics.

\subsection{Transport regimes of the AMO}
To extract the time-dependent effective spreading exponent, we employ a logarithmically binned upper-envelope finite-difference method. We divide \([\log t_{\min},\log t_{\max}]\) into \(n_b\) equal bins \(B_m\) and define
\begin{equation}
M_m=\max_{\log t\in B_m}W(t).
\label{eq:AMO_bin_maximum}
\end{equation}
After removing empty bins, we retain the first bin and subsequent bins satisfying \(M_m\geq M_{m-1}\). The representative point of each retained bin is chosen as
\begin{equation}
t_m^{*}=\underset{t:\log t\in B_m}{\operatorname{arg\,max}}\,W(t),
\qquad W_m^{*}=W(t_m^{*}).
\label{eq:AMO_representative_point}
\end{equation}
The local effective exponent is then calculated from consecutive retained points:
\begin{equation}
\kappa_r=
\frac{\log W_{r+1}^{*}-\log W_r^{*}}
{\log t_{r+1}^{*}-\log t_r^{*}}.
\label{eq:AMO_local_kappa}
\end{equation}
This procedure captures the upper spreading trend while reducing short-time oscillations.

To assess the sensitivity to representative-point selection, we compare three strategies for \(\alpha=(\sqrt{5}-1)/2\) at \(\lambda=0.5,\,1,\) and \(1.5\): maximum and minimum selection, which track the upper and lower envelopes, respectively, and mean selection, which averages \(\log t\) and \(\log W\) within each bin. All three strategies use the same logarithmic bins and finite-difference formula.

\begin{figure*}[htbp]
    \centering
    \begin{subfigure}{0.31\linewidth}
        \centering
        \includegraphics[width=\linewidth]{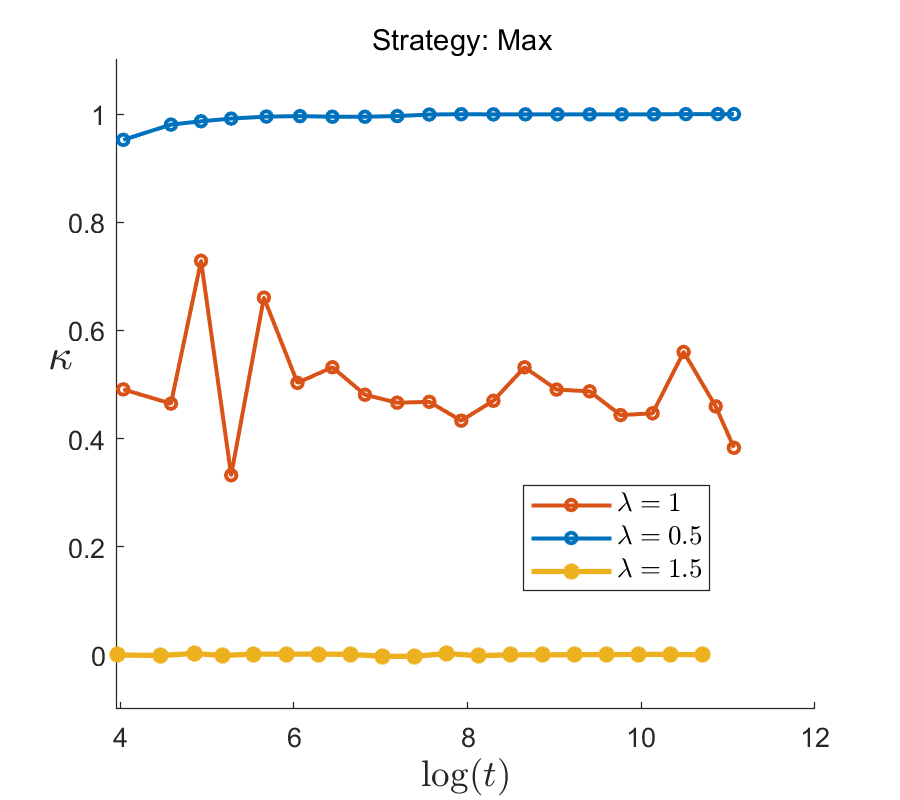}
        \subcaption*{(a) Golden mean: maximum}
    \end{subfigure}
    \hfill
    \begin{subfigure}{0.31\linewidth}
        \centering
        \includegraphics[width=\linewidth]{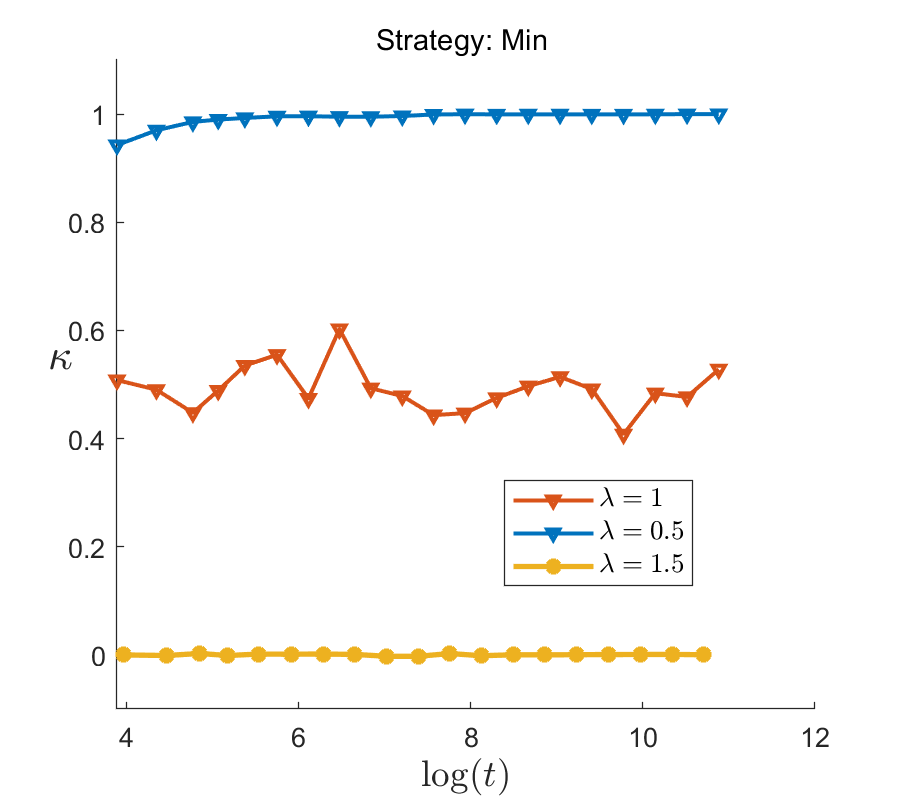}
        \subcaption*{(b) Golden mean: minimum}
    \end{subfigure}
    \hfill
    \begin{subfigure}{0.31\linewidth}
        \centering
        \includegraphics[width=\linewidth]{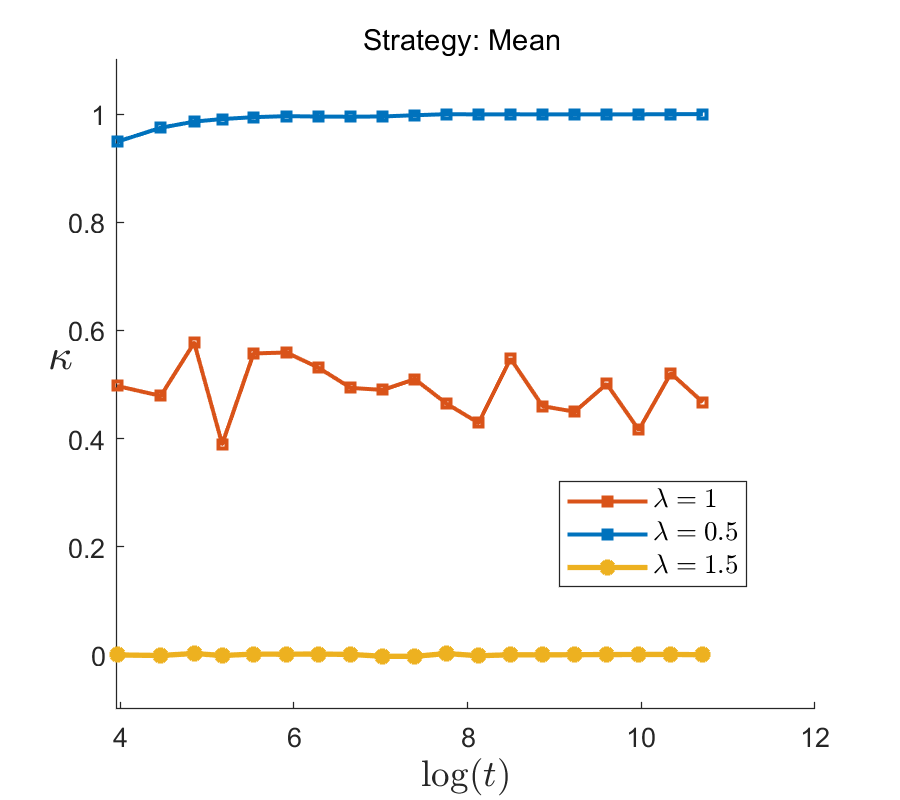}
        \subcaption*{(c) Golden mean: mean}
    \end{subfigure}


    \caption{Sensitivity of the local effective spreading exponent $\kappa$
    to the representative-point strategy for $\alpha=(\sqrt{5}-1)/2$. The columns use the
    maximum, minimum, and mean of each logarithmic time bin, respectively.}
    \label{fig:AMO_kappa_strategy}
\end{figure*}

Figure~\ref{fig:AMO_kappa_strategy} shows that the qualitative transport
classification is insensitive to these choices. For the golden-mean
frequency, all three strategies give $\kappa\simeq1$ at $\lambda=0.5$ and
$\kappa\simeq0$ at $\lambda=1.5$. At the critical coupling $\lambda=1$,
$\kappa$ fluctuates around an intermediate exponent. Thus, the pointwise
values of $\kappa$ depend on the representative-point rule, but the
qualitative separation among ballistic spreading, localization, and critical
anomalous dynamics remains robust. We use the maximum-selection strategy
below because it follows the upper envelope of $W(t)$ and resolves the
fast-spreading intervals most directly.

With this choice fixed, we next interpret the characteristic transport
regimes reproduced by the QBC evolution.
These three values correspond to the subcritical, self-dual, and supercritical regimes, respectively. In the subcritical regime, the AMO possesses a purely absolutely continuous spectrum. For highly localized initial states, this spectral property implies ballistic transport, with a non-time-averaged transport exponent equal to 1 \cite{Z-Z-2017}. Consequently, at $\lambda=0.5$, we expect $W(t)\sim t$ and $\kappa\simeq1$. In the supercritical regime, rigorous upper bounds on quantum dynamics indicate that the lower bound of the transport exponent is zero for any irrational frequency and phase \cite{D-T-2007}. Thus, the suppressed growth of $W(t)$ and the result of $\kappa\simeq0$ observed at $\lambda=1.5$ are consistent with the rigorous bounds of supercritical dynamics.

\begin{figure}[htbp]
    \centering
    \begin{subfigure}{0.32\linewidth}
        \centering
        \includegraphics[width=\linewidth]{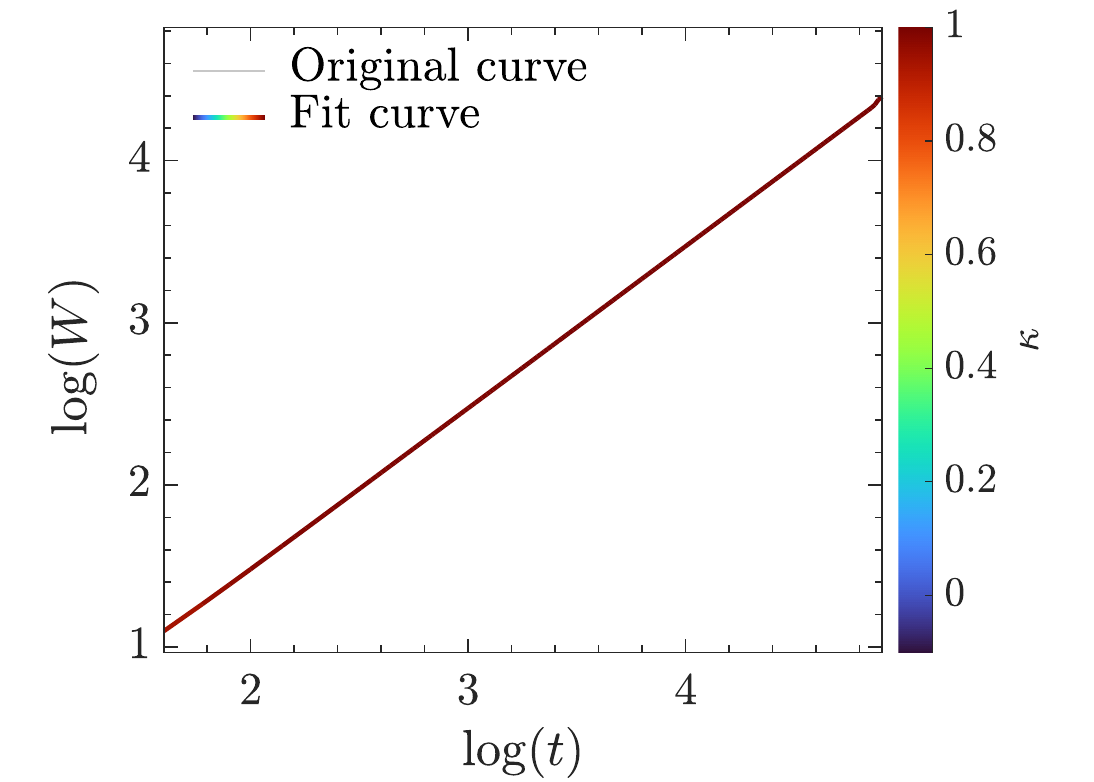}
        \subcaption*{(a) Extended state, $\lambda=0.5$}
    \end{subfigure}
     \begin{subfigure}{0.32\linewidth}
        \centering
        \includegraphics[width=\linewidth]{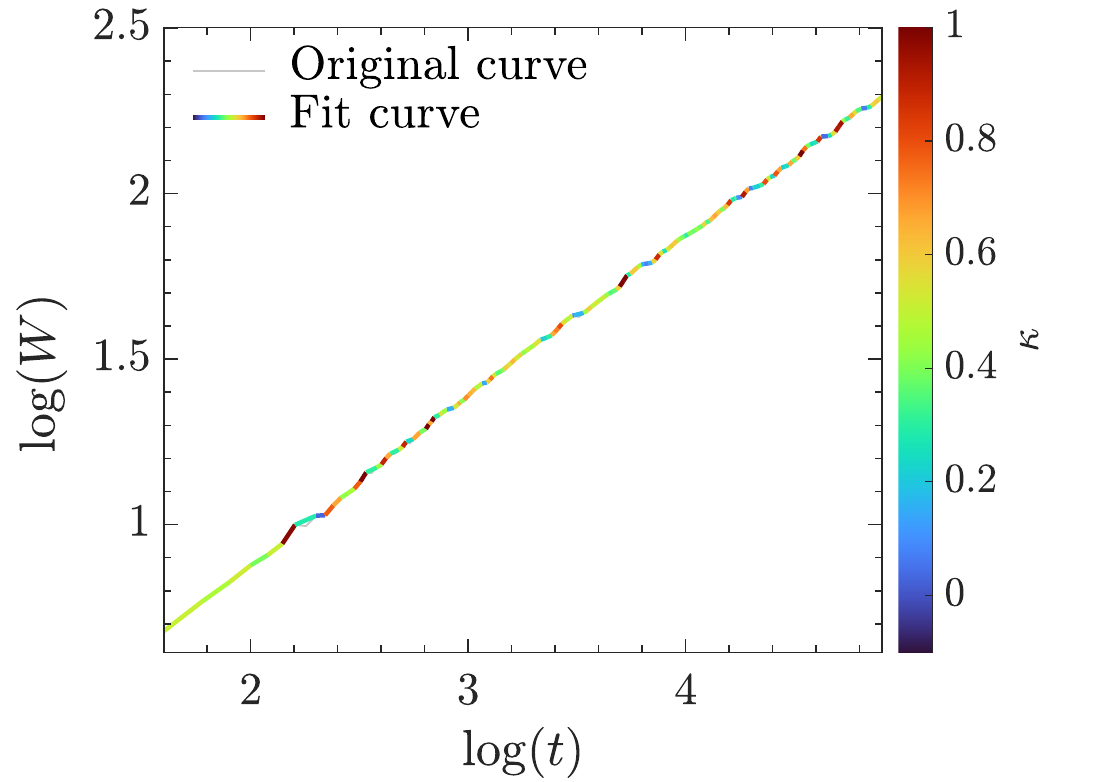}
        \subcaption*{(b)  Critical state, $\lambda=1$}
    \end{subfigure}
     \begin{subfigure}{0.32\linewidth}
        \centering
        \includegraphics[width=\linewidth]{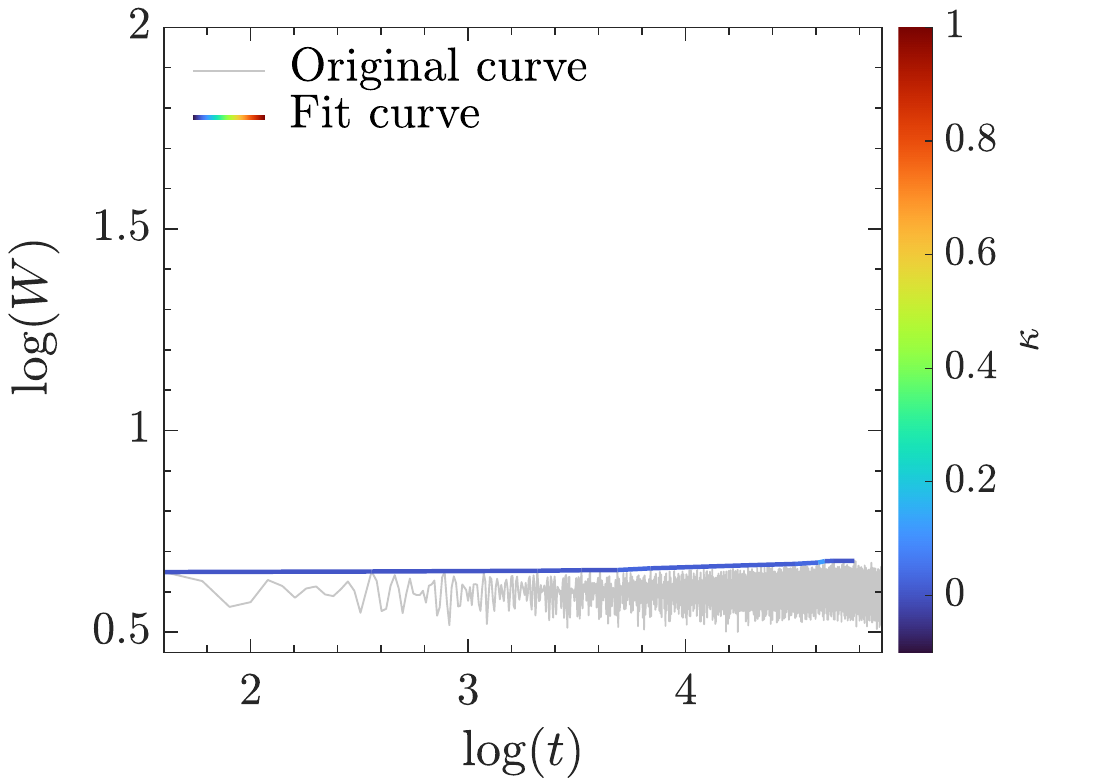}
        \subcaption*{(c) Localized state, $\lambda=1.5$}
    \end{subfigure}
    \caption{QBC wave-packet dynamics at the golden-mean frequency $\alpha=(\sqrt{5}-1)/2$. The gray curves show $\log W(t)$, while the colored curves show the log-binned upper envelope, with color indicating the local spreading exponent $\kappa$.}
    \label{fig:AMO_Dynamics_golden}
\end{figure}


Fig.~\ref{fig:AMO_Dynamics_golden} shows the wave packet dynamics at the golden-mean. The two cases agree at $\lambda=0.5$ and $\lambda=1.5$. For $\lambda=0.5$, $\log W(t)$ grows almost linearly with $\log t$, and the fitted exponent is close to $\kappa=1$. This agrees with the findings in \cite{Z-Z-2017}. For $\lambda=1.5$, the wave-packet width becomes bounded after a short initial time, and $\kappa$ is close to zero. This agrees with the conclusion in \cite{D-T-2007} that the lower transport exponent tends to zero for all irrational frequencies in the supercritical region.

\section{Conclusion}
\label{sec:conclusion}
We have introduced quasiperiodic boundary conditions (QBC) for the finite-size computation of quasiperiodic tight-binding operators. QBC keeps the original irrational frequency and works at any system size, without the Diophantine approximation error that limits PBC and OBC to continued-fraction sizes. For the almost Mathieu operator, QBC accurately reproduces the energy spectrum, eigenstates, and long-time dynamical behavior—including the box-counting dimension of the spectrum, the multifractal scaling properties of eigenstates, and dynamical characteristics across supercritical, critical, and subcritical regimes. A successive domain enlargement strategy reduces the CPU time and memory by an order of magnitude at machine-precision accuracy. Future work will address higher-dimensional and coupled quasiperiodic systems and higher-order boundary reconstructions.

\end{document}